\documentclass[11pt,a4paper]{article}

\usepackage[T1]{fontenc}
\usepackage[utf8]{inputenc}
\usepackage{lmodern}
\usepackage{amsmath,amssymb,amsthm,mathtools,latexsym}
\usepackage{microtype}
\usepackage[a4paper,left=27mm,right=27mm,top=26mm,bottom=27mm,headheight=15pt]{geometry}
\usepackage{tikz,pgfplots}
\pgfplotsset{compat=1.18}
\usepgfplotslibrary{groupplots}
\usepackage{fancyhdr}
\usepackage[hidelinks]{hyperref}

\hypersetup{
  pdftitle={Midpoint reconstruction and a Pfaffian criterion for Poisson linearization},
  pdfauthor={Amine Bahayou},
  pdfsubject={Poisson-Lie groups and Poisson linearization}
}

\allowdisplaybreaks[2]

\fancypagestyle{plain}{%
  \fancyhf{}
  \fancyfoot[C]{\footnotesize\thepage}
}

\newtheorem{Theorem}{Theorem}[section]
\newtheorem{Proposition}[Theorem]{Proposition}
\newtheorem{Lemma}[Theorem]{Lemma}
\newtheorem{Corollary}[Theorem]{Corollary}
\theoremstyle{definition}
\newtheorem{Example}[Theorem]{Example}
\theoremstyle{remark}

\numberwithin{equation}{section}

\newcommand{\g}{\mathfrak{g}}
\newcommand{\dualalg}{\mathfrak{h}}
\newcommand{\R}{\mathbb{R}}
\newcommand{\C}{\mathbb{C}}
\newcommand{\M}{\mathcal{M}}
\newcommand{\D}{\mathcal{D}}
\newcommand{\K}{\mathcal{K}}
\newcommand{\Cas}{\mathcal{C}}
\newcommand{\id}{\mathrm{id}}
\newcommand{\ee}{\mathfrak{e}(2)}
\newcommand{\ip}[2]{\langle #1,#2\rangle}
\DeclareMathOperator{\Ad}{Ad}
\DeclareMathOperator{\ad}{ad}
\DeclareMathOperator{\ord}{ord}
\DeclareMathOperator{\rank}{rank}
\DeclareMathOperator{\rad}{rad}
\DeclareMathOperator{\im}{im}
\DeclareMathOperator{\pr}{pr}
\DeclareMathOperator{\sinc}{sinc}

\title{Midpoint reconstruction and a Pfaffian criterion for Poisson linearization}
\author{Amine BAHAYOU\\[2pt]
  \small Department of Mathematics, Kasdi Merbah University, Ouargla 30000, Algeria\\
  \small E-mail: \href{mailto:amine.bahayou@gmail.com}{\texttt{amine.bahayou@gmail.com}}}
\date{}

\begin{document}
\maketitle

\begin{abstract}
Let $G$ be a connected, simply connected Poisson-Lie group with a flat left-invariant Riemannian metric. A symmetric product of exponentials gives a global analytic diffeomorphism from the Lie algebra to $G$. In this chart, the difference between the Poisson tensor and its linear part is determined by the metacurvature of the dual group at the identity. This tensor measures the failure of the Jacobi identity for the natural graded bracket on differential forms. For a compact rotation group, this gives an intrinsic reconstruction operator whose nonzero singular values are the cubes of the rotation-weight lengths.

We also give a necessary and sufficient criterion for linearizing vertical Poisson germs with four-dimensional fibres: the zero locus must be clean, and the Pfaffian must be Morse-Bott. For analytic data, these conditions are equivalent to formal, smooth, and analytic linearizability. For vertical multiplicative tensors, the first formal obstruction can occur only in degree three or five. Examples on a product of two planar motion groups realize both cases and show a global rank obstruction despite local analytic linearizability.
\end{abstract}



\vspace{0.5em}

\section{Introduction}\label{sec:intro}

A multiplicative Poisson bivector $\pi_G$ on a Lie group $G$ vanishes at
the identity. The differential at the identity of its right trivialization
is a Lie bialgebra cobracket $\xi\colon\g\to\Lambda^2\g$, which
determines a linear Poisson tensor $P_\xi$ on $\g$. If $G$ is connected and simply connected, the
cobracket integrates uniquely to $\pi_G$. This integration theorem does not,
however, provide coordinates in which $\pi_G$ agrees with $P_\xi$. We
consider two related questions: how to recover the nonlinear difference in
a natural global chart, and when that difference can be removed by an
arbitrary local change of coordinates.

Poisson linearization depends strongly on the isotropy Lie algebra. Conn's
theorems give analytic linearization for semisimple isotropy and smooth
linearization when the isotropy is of compact semisimple type
\cite{Con84,Con85,Con87}. For multiplicative structures, Ginzburg and
Weinstein proved global linearization on the dual of a standard compact
semisimple Poisson--Lie group \cite{GW92}, while Alekseev and Meinrenken
proved local linearization on the dual of a coboundary Poisson--Lie group
\cite[Theorem~1.1]{AM16}. Further results include low-dimensional motion
groups \cite{CA97,GM21}. The geometric hypothesis used here is different:
the group being linearized carries a flat left-invariant Riemannian metric.
No semisimplicity assumption on the dual Lie algebra, and no exactness
assumption on the dual cobracket, is imposed.

Suppose that $G$ is connected and simply connected and that its
left-invariant metric is flat. Milnor's structure theorem gives an
orthogonal decomposition $\g=A\oplus V$, where $V=[\g,\g]$ is abelian,
$A$ is abelian, and $A$ acts on $V$ by commuting skew-adjoint operators.
The symmetric-product map
\[
  \Phi(a+v)=\exp(a/2)\exp(v)\exp(a/2)
\]
is a global analytic diffeomorphism from $\g$ to $G$. In its constant
frame we write $\Phi^*\pi_G=P_\xi+\Delta$, where $P_\xi$ is the
linear Poisson tensor and $\Delta$ is the midpoint defect. The first
possible nonlinear term of $\Delta$ is cubic.

Our first main result shows that the entire defect is determined by the
metacurvature at the identity of the dual group equipped with the dual
metric. Metacurvature is the tensor obstruction to the Jacobi identity for
the natural graded bracket on differential forms associated with a flat
contravariant connection. The proof uses the algebraic formula of Bahayou
and Boucetta \cite[Theorem~3.1]{BB09}. Averaging over the compact torus
generated by the rotations splits every adjoint cocycle into an
equivariant part and a coboundary. The equivariant part contributes exactly
the linear Poisson tensor in midpoint coordinates. The coboundary is
determined by a unique primitive orthogonal to the fixed subspace, and the
midpoint formula expresses the full defect in terms of that primitive,
including its dependence on the translation variable. A second theorem
recovers the primitive from metacurvature by inverting the cube of a
positive rotation Casimir. It gives the singular values and optimal
stability constants of this reconstruction without a nonresonance
assumption on the weights. The image of the reconstruction operator is
the space of cocycle signals; the co-Jacobi identity imposes an additional
condition for such a signal to come from a Lie bialgebra. For related
cocycle normal forms and integration formulas, see \cite[Section~7]{Bah26};
for exact structures with vanishing metacurvature, see \cite{Bah23}.

A nonzero midpoint defect need not obstruct linearization in other
coordinates. We therefore study vertical Poisson germs on $A\times V$,
where the bivector is tangent to the four-dimensional fibre $V$ and its
coefficients depend only on the base variable $a\in A$. For a fixed volume
form on $V$, the half exterior square of the bivector is a scalar function
$p(a)$, its Pfaffian. Our second main result characterizes unrestricted
local linearization by two conditions: the zero locus of the bivector must
be a submanifold tangent to the kernel of its linear part, and the critical
locus of the Pfaffian must be a submanifold tangent to the kernel of its
Hessian. The necessity argument allows coordinate changes that mix base
and fibre variables. For sufficiency, a scalar normal form is lifted to a
fibrewise congruence with determinant one, and the construction remains
regular along the zero locus. For analytic germs, formal, smooth, and
analytic linearizability are equivalent. Related equivalence problems for
families of skew-symmetric matrices occur in singularity theory
\cite{BGH22,Has01}.

For the vertical multiplicative class, the zero locus is automatically
clean near the identity, and the Pfaffian involves at most two moving
frequencies. Its reduced critical value detects the first obstruction:
the quartic term pairs the linear tensor with the cubic metacurvature term
on the Hessian kernel, while the sextic term also records the displacement
of the transverse critical point. We prove that a nonzero reduced critical
value has order four or six. Thus the first formal obstruction, when
present, occurs in degree three or five, and formal linearizability through
degree five implies local analytic linearizability. Explicit examples on
the product of two simply connected planar motion groups realize both
orders. A further one-parameter family exhibits three distinct behaviours:
global analytic linearizability, failure of formal linearizability, and
local analytic linearizability with a global rank obstruction.

Section~\ref{sec:dual} fixes the duality conventions and establishes the
rotation-averaging decomposition. Sections~\ref{sec:midpoint} and
\ref{sec:spectral} contain the reconstruction theorem and its spectral
inverse. Section~\ref{sec:vertical} proves the Pfaffian criterion, and
Section~\ref{sec:orders} applies it to multiplicative families.
Section~\ref{sec:examples} studies the examples and global rank
transitions. The final sections discuss further questions and additional
consequences of the midpoint formula, including directional recovery and
changes of flat metric.

\section{Dual geometry and rotation averaging}\label{sec:dual}

We work over $\R$ in finite dimension. A pointed linearization sends the identity (or the origin of a
germ) to zero and pushes the given tensor to its linear part. Linearization through degree $k$ means
agreement of the Taylor polynomials through total degree $k$ in all variables. A formal equivalence is
an invertible formal change of coordinates with zero constant term. For a diffeomorphism $F$, pullback of
multivectors means pushforward by $F^{-1}$. Superscripts $L,R$ indicate left and right translations from
the identity. All group metrics below are left-invariant.

For a multiplicative Poisson bivector $\pi_G$, its right trivialization is the group cocycle
$c_\xi(g)=(dR_{g^{-1}})_g^{\wedge2}\pi_G(g)$. We use the determinant pairing on exterior powers, with
dual bracket $[\alpha,\beta]_{\dualalg}(x)=\langle \xi(x),\alpha\wedge\beta\rangle$. Thus $\xi=d_ec_\xi$
obeys
\begin{equation}\label{eq:cocycle}
 \xi([x,y])=\ad_x\xi(y)-\ad_y\xi(x).
\end{equation}
The co-Jacobi condition is the Jacobi identity of this transpose bracket. Any cocycle obeying
\eqref{eq:cocycle} integrates on the simply connected group, using
\begin{equation}\label{eq:groupcoc}
 c_\xi(gh)=c_\xi(g)+\Ad_g c_\xi(h),\qquad
 c_\xi(\exp x)=\int_0^1 e^{s\ad_x}\xi(x)\,ds .
\end{equation}
Here $\ad$ and $\Ad$ act by the induced exterior derivation and exterior representation, respectively.
Co-Jacobi is precisely the additional condition under which the integrated bivector is Poisson
\cite{Dri83,LW90}. Indeed the Lie algebra map $x\mapsto(x,\xi(x))$ to the semidirect product by the
exterior square integrates uniquely on the simply connected group. Its second component is $c_\xi$. The
Schouten square of the resulting multiplicative bivector is multiplicative, since multiplication relates
the product bivector to the group bivector and the Schouten bracket respects related fields. At the
identity the derivative of the square depends only on the linear term, as the tensor vanishes there. It
vanishes precisely by Jacobi for the transpose. A multiplicative trivector with zero derivative vanishes
on a connected group by the cocycle law. For $\delta_r(x)=\ad_x r$, $c_{\delta_r}(g)=\Ad_g r-r$.

The connected, simply connected dual Poisson--Lie group $H$ integrates the dual Lie algebra
$\dualalg=\g^*$ with cobracket $\rho$, the transpose of the bracket on $\g$; thus
$\langle\rho(X),x\wedge y\rangle=X([x,y]_\g)$ for $X\in\dualalg$ and $x,y\in\g$. The metrics on $G,H$ have dual inner products at the
identities. For a bivector $\pi$ use the anchor $\beta(\pi^\sharp\alpha)=\pi(\alpha,\beta)$ and the
cotangent bracket
\begin{equation}\label{eq:koszul}
 [\alpha,\beta]_\pi=\mathcal L_{\pi^\sharp\alpha}\beta-
 \mathcal L_{\pi^\sharp\beta}\alpha-d\pi(\alpha,\beta).
\end{equation}
The metric contravariant connection $\D$ is the torsion-free, metric connection for this anchor and
bracket \cite[Theorem~7]{Haw04}. It acts on exterior forms by the induced derivation. Its Koszul formula is the ordinary metric formula with the cotangent
bracket and derivatives along the anchor. Derivatives of scalar products use the anchor, so for invariant
forms the terms involving derivatives vanish and
\begin{equation}\label{eq:ckoszul}
 2\langle\D_\alpha\beta,\gamma\rangle
 =\langle[\gamma,\alpha]_\pi,\beta\rangle
  +\langle[\gamma,\beta]_\pi,\alpha\rangle
  +\langle[\alpha,\beta]_\pi,\gamma\rangle .
\end{equation}

All invariant one-forms in the connection formulas are left-invariant. For a flat torsion-free $\D$,
Hawkins's degree-zero bracket of forms extends $\{f,g\}=\pi(df,dg)$ by $\{f,\alpha\}=\D_{df}\alpha$, is a
derivation for wedge products, and is compatible with $d$ \cite[Section~2]{Haw07}. The bracket of
one-forms is symmetric and satisfies \cite[(10)]{BB09}
\begin{equation}\label{eq:bb10}
 \{\alpha,\beta\}=-\D_\alpha d\beta-\D_\beta d\alpha+
 d(\D_\beta\alpha)+[\alpha,d\beta]_\pi,
\end{equation}
where the last bracket extends the cotangent bracket by the graded derivation rule. We use
$X_f=\pi^\sharp df$, so that $X_f(g)=\{f,g\}$. The Schouten bracket extends the vector field bracket by
graded derivation and $[X,Q]=\mathcal L_XQ$ for a vector field $X$. The residual Jacobiator of the
bracket of forms is
\begin{equation}\label{eq:metadef}
 \M(df,\alpha,\beta)=
 \{f,\{\alpha,\beta\}\}-\{\{f,\alpha\},\beta\}-\{\{f,\beta\},\alpha\}.
\end{equation}
Hawkins proves that it defines a symmetric trilinear tensor with values in two-forms, and that its
vanishing is equivalent to the full graded Jacobi identity \cite[Theorems~2.2 and~2.3]{Haw07}. If
$\alpha$ is $\D$-parallel, applying $d$ to $\{f,\alpha\}=0$ gives $\{df,\alpha\}=-\D_{df}d\alpha$. The
product rule extends this to an arbitrary one-form in place of $df$. For two parallel forms
$\alpha,\gamma$, the last two terms in \eqref{eq:metadef} vanish, so symmetry gives
\begin{equation}\label{eq:parallel}
 \M(\alpha,\beta,\gamma)=-\D_\beta\D_\gamma d\alpha .
\end{equation}

By Milnor's theorem \cite[Theorem~1.5]{Mil76}, flatness of the ordinary metric on $G$ gives the
orthogonal decomposition
\begin{equation}\label{eq:milnor}
 \g=A\ltimes_D V,\qquad V=[\g,\g],\quad A=V^\perp .
\end{equation}
Both summands are abelian, and $D_a=\ad_a|_V$ is skew-adjoint. Since $\sum_a\operatorname{im}D_a=V$,
these commuting rotations have no common fixed vector in $V$. The usual Levi-Civita product on $\g$ is
$(a+v,y)\mapsto[a,y]$, as substitution in the Koszul formula shows. Set $W=\Lambda^2\g$,
 $B_a=\ad_a|_W$ and $S_v=\ad_v|_W$. In the constant frame on $\g$, the linear Poisson tensor is
 $P_\xi(x)=\xi(x)$. We write $R_G,R_H$ for ordinary curvatures and $K_G,K_H$ for the contravariant
curvatures. Identifying $\g=\dualalg^*$ with the invariant one-forms on $H$ now gives the following known
formula. We give the sign and vertical calculation because both enter the reconstruction.

\begin{Proposition}[Crossed flatness and algebraic metacurvature {\cite[Theorem~3.1]{BB09}}]\label{prop:BB}
Let $(G,\pi_G,g_G)$ and $(H,\pi_H,g_H)$ be dual connected, simply connected metric Poisson--Lie groups.
\begin{enumerate}
\item $R_G = 0 \iff K_H = 0$, and $R_H = 0 \iff K_G = 0$.
\item Suppose $R_G = 0$, with Milnor decomposition \eqref{eq:milnor}. Identifying $\g$ with
$\Omega^1_{\mathrm{inv}}(H)$, the metacurvature $\M_H$ of $\D^H$ is left-invariant and satisfies
\begin{equation}\label{eq:BB}
\M_H(a,b,c) = B_a B_b \xi(c) \quad (a,b,c \in A), \qquad \M_H(V,\g,\g) = 0.
\end{equation}
\end{enumerate}
\end{Proposition}

\begin{proof}
(1) For $x,y \in \Omega^1_{\mathrm{inv}}(H) \cong \g$, multiplicativity of $\pi_H$ makes $[x,y]_{\pi_H}$
left-invariant \cite{LW90,BB09}. Indeed \eqref{eq:koszul} evaluated on $X^L$ gives $(\mathcal
L_{X^L}\pi_H)(x,y)$, since the pairings with $X^L$ are constant. Differentiating multiplicativity along
right multiplication by $\exp(tX)$ gives $\mathcal L_{X^L}\pi_H=\rho(X)^L$. Thus $[x,y]_{\pi_H}=[x,y]_\g$
everywhere on $H$. Because $g_H$ is left-invariant, the cometric pairings $\ip{x}{y}$ are constant on
$H$, so \eqref{eq:ckoszul} reduces on $\g$ to the ordinary Levi-Civita product $\nabla^G$ of $\g$.
Tensoriality of curvature yields $K_H = 0 \iff R_G = 0$. Interchanging $G$ and $H$ gives the dual
equivalence.

(2) Assume $R_G = 0$. By (1) and Milnor's formula, $\D^H_{a+v} y = [a,y]_\g$ on $\g$. Every $a \in A$
satisfies $\D^H a = 0$ globally on $H$. Moreover, on left-invariant vector fields $X^L,Y^L$ of $H$, $(d_H
x)(X^L,Y^L) = -x([X,Y]_\dualalg) = -\ip{X\wedge Y}{\xi(x)}$, so $d_H x = -\xi(x)$. For $a,b,c \in A$,
\eqref{eq:parallel} yields $\M_H(c,a,b) = -\D^H_a \D^H_b d_H c = B_a B_b \xi(c)$, and symmetry of $\M_H$
gives the first identity in \eqref{eq:BB}.

For the vertical vanishing, fix $v \in V$ and $y \in \g$. By symmetry and polarization it suffices to
show $\M_H(v,y,y) = 0$. The map $E_y(\theta) := \D^H_\theta y$ is a bundle endomorphism of $T^*H$
vanishing on $V$. By \eqref{eq:bb10}, $\{y,y\}$ is left-invariant, so $\D^H_v\{y,y\} = 0$. Writing $v =
\sum_i h_i\,dg_i$ locally and applying \eqref{eq:metadef} together with the product identity
$\{h_i\theta, y\} = h_i\{\theta,y\} + \theta\wedge\D^H_{dh_i}y$, we obtain
\[
\begin{aligned}
\M_H(v,y,y)
&= -2\sum_i h_i \{E_y(dg_i), y\} \\
&= -2\Bigl\{\sum_i h_i E_y(dg_i),\, y\Bigr\} + 2\sum_i E_y(dg_i)\wedge E_y(dh_i) \\
&= -2(\Lambda^2 E_y)(d_H v),
\end{aligned}
\]
since $\sum_i h_i E_y(dg_i) = E_y(v) = 0$ and $d_H v = \sum_i dh_i \wedge dg_i$. For any $x,z \in \g$,
\eqref{eq:cocycle} implies $\xi([x,z]_\g) \in V\wedge\g$ because $[\g,\g]_\g = V$. As $V$ is spanned by
brackets, $d_H v = -\xi(v) \in V\wedge\g$. We may therefore expand $d_H v$ into simple terms each having
a factor in $V\subseteq\ker E_y$, whence $\M_H(v,y,y) = -2(\Lambda^2 E_y)(d_H v) = 0$.
\end{proof}

\subsection{Compact rotation averaging}
Assume $R_G = 0$ from now on. Let $T = \overline{\exp(\ad A)} \subset \mathrm{O}(\g)$ be the compact
connected torus of orthogonal Lie algebra automorphisms generated by $\ad A$, acting trivially on $A$ and
by rotations on $V$. Write $W^T$ for the fixed subspace, $N = (W^T)^\perp$, ${\mathcal I} = W^\g$, and
$W_1 = (A\wedge V)\oplus \Lambda^2 V$. Note that $S_v$ maps $\Lambda^2 A$ into $A\wedge V$, maps $A\wedge
V$ into $\Lambda^2 V$, and kills $\Lambda^2 V$. In particular,
\begin{equation}\label{eq:nilp}
S_v^2|_{W_1} = 0 \qquad (v \in V).
\end{equation}
The torus $T$ acts on adjoint $1$-cochains by $(t\cdot\xi)(x) = (\Lambda^2 t)\xi(t^{-1}x)$.

\begin{Lemma}[Rotation averaging]\label{lem:avg}
Every adjoint $1$-cocycle $\xi\colon \g \to W$ admits a unique decomposition
\[
\xi = \eta + \delta_r, \qquad \eta = \int_T t\cdot\xi\,dt, \qquad r \in N,
\]
with normalized Haar measure on $T$. Moreover, $\eta(A) \subset {\mathcal I}$, and both $\eta(V)$ and $N$
lie in $W_1$.
\end{Lemma}

\begin{proof}
Differentiating $t\cdot\xi$ along $a \in A$ gives $B_a\xi(x) - \xi([a,x]_\g) = [x,\xi(a)]_\g =
\delta_{\xi(a)}(x)$ by \eqref{eq:cocycle}. Hence the exponential subgroup acts trivially on the
finite-dimensional cohomology space $H^1(\g,W)$, and by continuity so does its closure $T$. Averaging
over $T$ shows $\xi - \eta = \delta_{r_0}$ for some $r_0 \in W$. Since averaging commutes with $\delta$,
setting $r = r_0 - \int_T (\Lambda^2 t)r_0\,dt \in N$ leaves $\delta_r = \xi - \eta$. Uniqueness holds
because ${\mathcal I} \subset W^T$ is orthogonal to $N$.

For $a \in A$ and $v \in V$, $T$-equivariance gives $\eta(a) \in W^T$ and $\eta([a,v]_\g) = B_a\eta(v)$.
Substituting into \eqref{eq:cocycle} yields $S_v\eta(a) = 0$, so $\eta(A) \subset {\mathcal I}$. The
$\Lambda^2 A$-projection of $\eta|_V$ is an equivariant map from $V$ (which has no nonzero $T$-fixed
vectors) to the trivial representation $\Lambda^2 A$, hence zero. Finally, $\Lambda^2 A \subset W^T$
implies $N \subset W_1$.
\end{proof}

The splitting is linear on cocycles. The averaging argument uses the cocycle identity alone. In the
midpoint calculation the two summands are integrated as multiplicative bivectors, for which that identity
suffices.
\section{The global midpoint reconstruction theorem}\label{sec:midpoint}

Because $G$ is connected and simply connected with Lie algebra $\g = A \ltimes_D V$, we identify $G$
globally with $A \times V$ under the product
\[
(a,u)(b,w) = (a+b,\, u + e^{D_a}w),
\]
where $(a,u) = \exp(u)\exp(a)$. In these coordinates the symmetric-product chart takes the form
\begin{equation}\label{eq:phi}
\Phi(a+v) = \exp(a/2)\exp(v)\exp(a/2) = \bigl(a,\, e^{D_a/2}v\bigr),
\end{equation}
with global real-analytic inverse $(a,u) \mapsto a + e^{-D_a/2}u$ and $d_0\Phi = \id$. The Lie
exponential sends $a+v$ to $\bigl(a, \int_0^1 e^{sD_a}v\,ds\bigr)$, which fails to be a diffeomorphism
whenever a nonzero rotation weight takes a nonzero integer multiple of $2\pi$.

\begin{Theorem}[Global midpoint reconstruction]\label{thm:main}
Let $G$ be a connected, simply connected Poisson--Lie group with a flat left-invariant Riemannian metric
and let $H$ carry the dual metric. The map $\Phi$ is a global analytic diffeomorphism tangent to the
identity. Put $M(a,b,c)=\M_H(a,b,c)_{e_H}$ for $a,b,c\in A$. The unique $r\in N$ of Lemma~\ref{lem:avg}
satisfies
\begin{equation}\label{eq:intro-M}
 M(a,b,c)=B_aB_bB_cr,
\end{equation}
and the global difference $\Delta=\Phi^*\pi_G-P_\xi$ is
\begin{equation}\label{eq:intro-defect}
 \Delta(a+v)=\bigl(2\sinh(B_a/2)-B_a\bigr)r
       +S_v\bigl(\cosh(B_a/2)-I\bigr)r .
\end{equation}
In particular,
\begin{equation}\label{eq:intro-cubic}
 [t^3]\Delta(ta)=\tfrac1{24}M(a,a,a).
\end{equation}
For a fixed flat metric Lie algebra, two cobrackets have equal unit metacurvature precisely when their
global midpoint differences agree. The midpoint chart linearizes $\pi_G$ precisely when $\xi$ is
equivariant under the rotation torus, or equivalently when the differential-form bracket on $H$ satisfies
graded Jacobi.
\end{Theorem}

\begin{proof}
By Proposition~\ref{prop:BB}, $M(a,b,c)=B_aB_b\xi(c)$. Since $\xi(c)=\eta(c)+B_c r$ and $\eta(c)$ is
fixed by $T$, this proves \eqref{eq:intro-M}.
Since group cocycle integration \eqref{eq:groupcoc} requires only \eqref{eq:cocycle} and is linear in the
infinitesimal cocycle, we compute $\Phi^*\pi_\xi$ separately on the two summands $\eta$ and $\delta_r$ of
Lemma~\ref{lem:avg}, without assuming co-Jacobi for $\eta$.

Identify each tangent space of $G = A\times V$ with $A\oplus V$ via the coordinate frame, and set $u =
e^{D_a/2}v$. Differentiating \eqref{eq:phi} and right translation gives
\[
d\Phi_{a+v}(b+w) = \bigl(b,\, e^{D_a/2}w + \tfrac12 D_b u\bigr), \qquad
d_e R_{(a,u)}(b+w) = (b,\, w + D_b u).
\]
On $\g$, the vertical adjoint $\ad_u(b+w) = -D_b u$ has square zero, so $d_e R_{(a,u)} = e^{-\ad_u}$ and
$d\Phi_{a+v} = e^{-\frac12\ad_u}e^{\frac12\ad_a}$. Passing to exterior squares, the pullback of any
multiplicative bivector $\pi_\zeta(a,u) = e^{-S_u} c_\zeta(a,u)$ is
\begin{equation}\label{eq:pull}
(\Phi^*\pi_\zeta)(a+v) = e^{-B_a/2} e^{-S_u/2} c_\zeta(a,u), \qquad e^{-B_a/2} S_u = S_v e^{-B_a/2}.
\end{equation}
The second identity is $\Ad$-equivariance under the half-rotation $e^{-D_a/2}u = v$. The order of the
operators in \eqref{eq:pull} is essential.

Factor $(a,u) = \exp(u)\exp(a)$ in \eqref{eq:groupcoc}. For the $T$-equivariant cocycle $\eta$,
Lemma~\ref{lem:avg} and \eqref{eq:nilp} give $B_a\eta(a) = S_u\eta(a) = 0$ and $S_u^2\eta(u) = 0$, whence
\[
c_\eta(a,u) = c_\eta(\exp u) + e^{S_u} c_\eta(\exp a) = \eta(u) + \tfrac12 S_u\eta(u) + \eta(a).
\]
On this expression $e^{-S_u/2}=I-\tfrac12S_u$, since both summands lie in
$\ker S_u^2$ and $S_u\eta(a)=0$. The shear therefore cancels the quadratic
term, leaving $\eta(u)+\eta(a)$. The half-rotation $e^{-B_a/2}$ then yields
$\eta(v)+\eta(a)=P_\eta(a+v)$ by $T$-equivariance. Thus the equivariant part contributes nothing to
$\Delta$.

For the coboundary $\delta_r$, we have $c_{\delta_r}(a,u) = (\Ad_{(a,u)} - I)r = (e^{S_u}e^{B_a} - I)r$.
Substituting into \eqref{eq:pull} and moving $e^{-B_a/2}$ past the shear gives
\[
(\Phi^*\pi_{\delta_r})(a+v) = \bigl(e^{S_v/2}e^{B_a/2} - e^{-S_v/2}e^{-B_a/2}\bigr)r.
\]
Since $r \in N \subset W_1$ and $W_1$ is $B_a$-invariant, \eqref{eq:nilp} truncates both shear
exponentials at their linear terms: $e^{\pm S_v/2} = I \pm \frac12 S_v$. Subtracting $P_{\delta_r}(a+v) =
(B_a + S_v)r$ yields \eqref{eq:intro-defect}.

Expanding \eqref{eq:intro-defect} at the origin shows that $\Delta$ is odd, affine in $v$, has zero
two-jet, and has cubic homogeneous part
\begin{equation}\label{eq:cubic}
Q_3(a+v) = \frac{1}{24}B_a^3 r + \frac{1}{8}S_v B_a^2 r.
\end{equation}
Evaluating on $ta$ gives \eqref{eq:intro-cubic} by \eqref{eq:intro-M}; here $[t^3]$ denotes the
coefficient of $t^3$, and the corresponding third derivative
$\left.\frac{d^3}{dt^3}\right|_{t=0}\Delta(ta)$ equals $\frac14 M(a,a,a)$. Because the commuting operators
$B_a$ are skew-adjoint on $W$, their common kernel is $W^T$: if $B_a^3 r = 0$ for all $a \in A$, then
$\ker B_a^3=\ker B_a$ implies $B_a r=0$ for all $a \in A$, hence $r = 0$ on $N$. Thus \eqref{eq:intro-M}
determines $r$ uniquely and reconstructs the entire defect \eqref{eq:intro-defect}.

Equality of two defects gives equality of the horizontal cubics, hence equality of the full metacurvature
by polarization and Proposition~\ref{prop:BB}. The converse follows from uniqueness of $r$. In
particular, $\Delta=0$ is equivalent to $r=0$, which is equivalent to equivariance of $\xi$ by
Lemma~\ref{lem:avg}. Hawkins's Jacobi criterion then gives the last equivalence.
\end{proof}

\begin{Example}[Visibility of the transverse shear in dimension three]
On the Euclidean motion algebra $\ee$ with orthonormal basis $(s,e,f)$ and brackets $[s,e] = f$, $[s,f] =
-e$, $[e,f] = 0$, take $r = s\wedge e \in N$. Then $\delta_r(s) = s\wedge f$, $\delta_r(e) = e\wedge f$,
$\delta_r(f) = 0$. Its transpose has nonzero brackets $[s^*,f^*]_\dualalg = s^*$ and $[e^*,f^*]_\dualalg
= e^*$, which satisfy Jacobi. Here $M(s,s,s) = -s\wedge f$ and $S_e r = e\wedge f$, so
\eqref{eq:intro-defect} gives
\[
\Delta(ts + e) = \bigl(2\sin(t/2) - t\bigr)s\wedge f + \bigl(\cos(t/2) - 1\bigr)e\wedge f.
\]
The second term vanishes on the horizontal axis $v = 0$, yet is completely fixed by the same primitive
$r$ recovered from $M(s,s,s)$.
\end{Example}

\section{Spectral inversion and realizability}\label{sec:spectral}
Equip $S^3 A^*\otimes W$ with the inner product inherited from the full ordered tensor product
$(A^*)^{\otimes 3}\otimes W$, so that $\|U\|^2 = \sum_{i,j,k} \|U(a_i,a_j,a_k)\|^2$ for any orthonormal
basis $(a_i)$ of $A$. Write $B_i = B_{a_i}$, define the positive rotation Casimir $\Cas = -\sum_i B_i^2$,
and define $\K\colon N \to S^3 A^*\otimes W$ by $(\K r)(a,b,c) = B_a B_b B_c r$.

\begin{Theorem}[Spectral inversion and optimal linear stability]\label{thm:spectral}
On $N$, $\K^*\K = \Cas^3$, and the unique moving primitive $r$ is recovered intrinsically by
\begin{equation}\label{eq:inverse}
r = \Cas^{-3}\K^* M, \qquad \K^* U = -\pr_N \sum_{i,j,k} B_i B_j B_k\, U(a_i,a_j,a_k).
\end{equation}
Decompose $N = \bigoplus_\lambda N_\lambda$ orthogonally into real weight blocks corresponding to
unordered pairs $\{\pm\lambda\}$ of nonzero real frequencies (the eigencharacters on $W_\C$ are $\pm
i\lambda$). On $N_\lambda$, the singular value of $\K$ is $\|\lambda\|^3$ with real multiplicity $\dim_\R
N_\lambda$ \textup{(}multiplicities add for equal weight lengths\textup{)}. If $N \neq \{0\}$ and $l, L$
denote the minimal and maximal nonzero weight lengths in $N$, then
\begin{equation}\label{eq:bounds}
l^3\|r\| \le \|\K r\| \le L^3\|r\|, \qquad \|\Cas^{-3}\K^*(M+E) - r\| \le l^{-3}\|E\|
\end{equation}
for all $r \in N$, $M=\K r$ and $E \in S^3 A^*\otimes W$. The constants are optimal on the linear space
of adjoint cocycle signals $\im\K$.
\end{Theorem}

\begin{proof}
Skew-adjointness of each $B_i$ yields the formula for $\K^*$. Because the operators $B_i$ commute,
\[
\K^*\K r = -\sum_{i,j,k} B_i B_j B_k B_i B_j B_k r = \Bigl(-\sum_i B_i^2\Bigr)^3 r = \Cas^3 r.
\]
Simultaneous unitary diagonalization on $W_\C$ gives eigenvalues $i\lambda(a)$ for $B_a$. Hence $\Cas$
acts on $N_\lambda$ by $\sum_i \lambda(a_i)^2 = \|\lambda\|^2 > 0$, while its kernel on $W$ is $W^T$.
This establishes \eqref{eq:inverse} and the singular values of $\K$. The left inverse $\Cas^{-3}\K^*$
annihilates $(\im\K)^\perp$ and acts with norm $l^{-3}$ on $\im\K$, giving \eqref{eq:bounds}. Equality is
attained on a weight block of minimal or maximal length (and for $E$ in its image under $\K$).
\end{proof}

The mixed summand $A\wedge V$ contributes the vector weights. On $\Lambda^2 V$ one takes sums of weights
of distinct complex basis vectors, allowing opposite weights and multiplicities. The horizontal exterior
square is fixed. Repeated characters, additive resonances, and central directions are all handled
automatically by grouping into real weight blocks before inversion. If $V\ne\{0\}$, at least one vector
weight is nonzero and $A\wedge V$ contains a nonzero moving weight block. Thus $N=\{0\}$ holds precisely
when $\g$ is abelian. In that case $G$ is additive and every multiplicative tensor is already linear.

Every signal $U \in \im\K$ is realized by the adjoint $1$-cocycle $\delta_r$ with $r = \Cas^{-3}\K^* U$,
and $\K\Cas^{-3}\K^*$ is the orthogonal projector onto $\im\K$. Realizing $U$ as the dual metacurvature
of a genuine Lie bialgebra imposes the additional nonlinear requirement that there exist a
$T$-equivariant cocycle $\eta$ for which $\xi = \eta + \delta_r$ satisfies co-Jacobi. The next example
shows that this nonlinear subset can be strictly smaller than $\im\K$. In particular,
Theorem~\ref{thm:spectral} makes no sharpness claim restricted to Lie bialgebra signals.

\begin{Example}[A cocycle signal with no Lie bialgebra realization]
Let $A = \R s$ act on two orthogonal planes $V_1 \oplus V_2$ with orthonormal bases $(e_i,f_i)$, $[s,e_1]
= f_1$, $[s,f_1] = -e_1$, $[s,e_2] = 3f_2$, $[s,f_2] = -3e_2$, and set $r = s\wedge e_1 \in N$. We claim
that $\K r \in \im\K$ is not the metacurvature of any Lie bialgebra on this metric Lie algebra.

The rotation weights on $\Lambda^2 V$ are $0, 2, 4$ up to sign, disjoint from the vector weights $1, 3$
on $V$. Hence any $T$-equivariant cocycle $\eta$ has $\eta(s) = \alpha\omega_1 + \beta\omega_2$ (where
$\omega_i = e_i\wedge f_i$) and $\eta(v_i) = s\wedge M_i v_i$ on $V_i$, with $M_i$ commuting with $J_i =
D_s|_{V_i}/w_i$ ($w_1=1, w_2=3$). On $v_1 \in V_1$ and $v_2 \in V_2$, the cocycle identity
$[v_1,\eta(v_2)]_\g = [v_2,\eta(v_1)]_\g$ reads
\[
D_s v_1 \wedge M_2 v_2 = -M_1 v_1 \wedge D_s v_2 \qquad \text{in } V_1 \wedge V_2 \cong V_1\otimes V_2.
\]
Since $D_s|_{V_i}$ is invertible, write $P_i=M_i(D_s|_{V_i})^{-1}$.
The tensor equation becomes $u_1\otimes P_2u_2=-P_1u_1\otimes u_2$
for all $u_i\in V_i$. In particular, $P_1$ and $P_2$ preserve each line,
so $P_i=k_i I$ with $k_1=-k_2$. Thus $M_i=k_i D_s|_{V_i}$. Evaluating the
cocycle identity on $(e_i,f_i)$ within $V_i$ gives
$2k_i D_s e_i\wedge D_s f_i=0$. Since $D_s e_i,D_s f_i$ are independent,
$k_1=k_2=0$ and $\eta(V)=0$.

For $\xi = \eta + \delta_r$, one computes $\delta_r(s) = s\wedge f_1$, $\delta_r(e_1) = e_1\wedge f_1$,
$\delta_r(f_1) = 0$, $\delta_r(e_2) = 3e_1\wedge f_2$, and $\delta_r(f_2) = -3e_1\wedge e_2$. In the dual
basis $(S, E_1, F_1, E_2, F_2)$ of $\dualalg$, the nonzero transpose brackets are
\[
\begin{aligned}
 [S,F_1]_\dualalg &= S, & [E_1,F_1]_\dualalg &= \alpha S+E_1, & [E_2,F_2]_\dualalg &= \beta S,\\
 [E_1,E_2]_\dualalg &= -3F_2, & [E_1,F_2]_\dualalg &= 3E_2.
\end{aligned}
\]
The Jacobiator $[E_1,[F_1,E_2]_\dualalg]_\dualalg + [F_1,[E_2,E_1]_\dualalg]_\dualalg +
[E_2,[E_1,F_1]_\dualalg]_\dualalg$ equals $3F_2 \neq 0$, independently of $\alpha$ and $\beta$. Thus no
equivariant completion $\eta$ satisfies co-Jacobi.
\end{Example}

\section{Arbitrary changes of coordinates and vertical germs}\label{sec:vertical}

\subsection{The cubic Poisson-cohomology obstruction}
In arbitrary dimension, Theorem~\ref{thm:main} yields $\Phi^*\pi_G = P_\xi + Q_3 + O(|x|^5)$. Before
asking whether $Q_3$ obstructs unrestricted formal linearization, one must account for quadratic
coordinate changes.

\begin{Proposition}[The cubic class]\label{prop:cubic}
The homogeneous cubic bivector $Q_3$ in \eqref{eq:cubic} defines a cohomology class $[Q_3] \in
H^2(\dualalg, S^3\dualalg)$. This class vanishes if and only if $(G,\pi_G)$ is linearizable through
degree three by an arbitrary pointed coordinate change.
\end{Proposition}

\begin{proof}
The degree-three part of $[\Phi^*\pi_G,\Phi^*\pi_G]=0$ is $2[P_\xi,Q_3]=0$. For a flow generated by $X$,
pullback acts by $\exp([X,\cdot])$ and pushforward by $\exp(-[X,\cdot])$. Evaluating polynomial
multivectors of degree three on differentials of linear functions identifies them with
Chevalley--Eilenberg cochains of $\dualalg$ with coefficients in $S^3\dualalg$, intertwining
$[P_\xi,\cdot]$ with the coboundary operator for the module action $\alpha\cdot
f=\{\ell_\alpha,f\}_{P_\xi}$. Indeed the derivative terms on linear arguments are the module actions and
the remaining terms insert $\{\ell_\alpha,\ell_\beta\}=\ell_{[\alpha,\beta]}$ with the alternating
cochain signs.

Composing any pointed coordinate equivalence with a linear Poisson automorphism normalizes its derivative
to the identity. Any normalized formal diffeomorphism can be factored through degree three as
$\exp(X_3)\circ\exp(X_2)$, where $X_2, X_3$ are homogeneous polynomial vector fields of degrees two and
three. Because neither $P_\xi$ nor $\Phi^*\pi_G$ has a quadratic term, preserving the vanishing of the
quadratic term forces $[X_2, P_\xi] = 0$. The quadratic correction $\frac12 [X_2,[X_2,P_\xi]]$ to degree
three therefore vanishes automatically, so the cubic correction is the coboundary generated by $X_3$.
Conversely, any cubic coboundary is removed through degree three by the corresponding cubic polynomial
flow.
\end{proof}

\subsection{The Pfaffian criterion}
We now leave the group setting. Consider a base vector space $A$, a four-dimensional vector space $V$,
and a smooth or real-analytic germ $\Pi\colon (A,0) \to (\Lambda^2 V, 0)$. Regarded as a vertical
bivector on $A\times V$ independent of the fibre variable $v \in V$, $\Pi$ is automatically Poisson. Set
$L = d_0\Pi$, viewed also as a linear vertical Poisson tensor on $A\times V$. Fix a volume element
$\Omega \in \Lambda^4 V \setminus \{0\}$ and define the quadratic form $q$ and symmetric bilinear pairing
$b$ on $\Lambda^2 V$ by
\[
q(w)\Omega = \tfrac12 w\wedge w, \qquad b(w,z)\Omega = w\wedge z.
\]
Then $b(w,w) = 2q(w)$, and $b$ is nondegenerate of signature $(3,3)$, as is seen by pairing complementary
basis wedges. The \emph{Pfaffian} of the family is $p := q\circ\Pi$, with quadratic part $p_2 := q\circ
L$.

We call $p$ Morse--Bott at zero if its critical set is a submanifold germ whose tangent space at zero is
the Hessian kernel. We write $\rad p_2$ for the radical of the polar bilinear form of $p_2$,
equivalently $\ker D^2p(0)$. This definition includes $p_2=0$: in that case the
Morse--Bott property requires $p$ to vanish identically near zero, since $p(0)=0$.

Call the zero locus $Z = \Pi^{-1}(0) \subset A$ of a smooth (resp.\ analytic) vertical germ $\Pi\colon
(A,0) \to (\Lambda^2 V, 0)$ \emph{clean} if $Z$ is a smooth (resp.\ analytic) submanifold germ at $0$
with $T_0 Z = \ker L$.

\begin{Theorem}[Clean Pfaffian criterion for general vertical families]\label{thm:clean}
Let $\dim V = 4$, and let $\Pi\colon (A,0) \to (\Lambda^2 V, 0)$ be a vertical Poisson germ with linear
part $L = d_0\Pi$ and Pfaffian $p = q\circ\Pi$.
\begin{enumerate}
\item If $\Pi$ is smooth, then $\Pi$ is smoothly locally Poisson linearizable at $0$ if and only if its
zero locus is clean and $p$ is Morse--Bott at $0$.
\item If $\Pi$ is real-analytic, then formal, smooth, and local analytic Poisson linearizability at $0$
are all equivalent to cleanness of the zero locus and the Morse--Bott property of $p$ at $0$.
\end{enumerate}
Whenever the conditions hold, there is a smooth linearization (real-analytic for real-analytic input)
of the form $(a,v)\mapsto(\psi(a),C(a)v)$, with $C(a)\in\mathrm{SL}(V)$ and derivative equal to the
identity at $(0,0)$.
\end{Theorem}

\subsection{Scalar normal form and fibre congruence}

Split $A = X \oplus Y$, where $Y = \rad p_2$. On $X$ write $p_2(x)=x^{\mathsf T}H_0x$ with $H_0$
symmetric and nonsingular. Write $a = (x,y) \in X \oplus Y$.

\begin{Lemma}[Splitting lemma]\label{lem:splitting}
In either the smooth or real-analytic category, there exists a local base diffeomorphism $\psi$ of
$(A,0)$ tangent to the identity such that
\begin{equation}\label{eq:scalar}
p(a) = p_2(\psi(a)) + h(y),
\end{equation}
where $h(y) = p(\chi(y),y)$ is the critical value along the unique graph $x = \chi(y)$ solving
$\partial_x p(x,y) = 0$ near $0$ \textup{(}with $\chi(0) = 0$, $d_0\chi = 0$, and $h = p$ if $X =
\{0\}$\textup{)}. The function $p$ is Morse--Bott at $0$ if and only if $h = 0$ as a germ.
\end{Lemma}

\begin{proof}
If $X = \{0\}$, setting $\psi = \id_A$ and $h = p$ gives \eqref{eq:scalar} and the Morse--Bott
characterization immediately. Assume henceforth that $X \neq \{0\}$. Since $\partial_x p(0,0) = 0$ and
$D^2_{xx} p(0,0) = 2H_0$ is invertible, the implicit function theorem produces the smooth or analytic
graph $x = \chi(y)$ solving $\partial_x p(\chi(y),y) = 0$. Writing the
second-order Taylor remainder in $x - \chi(y)$ by radial integration gives
\[
p(x,y) = h(y) + (x-\chi(y))^{\mathsf{T}} H(x,y) (x-\chi(y)),
\]
where $H(x,y)$ is symmetric and $H(0,0) = H_0$. Put $E(x,y) = H_0^{-1} H(x,y) - I$. Because $H_0$ and $H$
are symmetric, $E^{\mathsf{T}} H_0 = H_0 E$. Near the origin the binomial series $S(x,y) =
\sum_{n=0}^\infty \binom{1/2}{n} E(x,y)^n$ converges in the same regularity class (smooth or analytic),
satisfies $S^{\mathsf{T}} H_0 = H_0 S$ term by term, and yields $S^{\mathsf{T}} H_0 S = H_0 S^2 = H$.
Setting $\psi(x,y) = \bigl(S(x,y)(x-\chi(y)),\, y\bigr)$ gives a diffeomorphism tangent to the identity
satisfying \eqref{eq:scalar}.

In the coordinates $(x',y) = \psi(x,y)$, the critical locus of $p$ is $\{x' = 0,\ dh(y) = 0\} \subset
\{0\}\times Y$, while the Hessian kernel at $0$ is $\{0\}\times Y$ because $h$ vanishes to order at least
three. The critical locus is a submanifold germ tangent to $\{0\}\times Y$ if and only if it contains a
neighborhood of $0$ in $\{0\}\times Y$, which is equivalent to $dh = 0$ and hence $h = 0$ near $0$.
\end{proof}

The order of the reduced value is independent of the transverse complement. To see this, work in the
split coordinates $p=x^{\mathsf T}H_0x+h(y)$. The stationary graph for another complement is tangent to
$Y$ and can again be parametrized by $y$. Its transverse directions in these coordinates have the form
$(u,T(x,y)u)$, since their projection to $X$ is invertible near zero. Stationarity gives
\[
 2H_0x+T(x,y)^{\mathsf T}\nabla h(y)=0.
\]
If $h$ has order $m\ge3$, then $x$ has order at least $m-1$, so the new value differs from $h$ by a term
of order at least $2m-2>m$. Reparametrizing the graph preserves the order. If $h$ vanishes identically
then $x=0$. The same argument preserves flatness of a smooth Taylor series.

\begin{Lemma}[Projection along the zero section]\label{lem:projection}
Suppose a pointed ambient map $F$ with invertible derivative sends $\Pi$ to $L$ through degree $k\ge1$.
After normalization by a linear Poisson automorphism, set
\[
 \phi(a)=F_A(a,0),\qquad D(a)=\partial_v F_V(a,0).
\]
Then $\phi$ is tangent to the identity, $D(0)=I$, and
\begin{equation}\label{eq:projection}
 (\Lambda^2D(a))\Pi(a)=L(\phi(a))+O(|a|^{k+1}).
\end{equation}
The same assertion holds for exact equivalences without a remainder, including formal series.
\end{Lemma}

\begin{proof}
Comparison of linear terms makes $d_0F$ an automorphism of $L$. Compose with its inverse. Evaluate the
pushforward at $F(a,0)$ and project to $\Lambda^2V$. Since the source is vertical, every surviving factor
uses only the vertical block $D(a)$. The target depends only on the base. This proves
\eqref{eq:projection}, with invertibility of both blocks near zero.

In particular the map $(a,v)\mapsto(\phi(a),D(a)v)$ works to the same order, even if $F$ mixes the variables.
\end{proof}

\begin{Lemma}[Necessity to finite order]\label{lem:necessary}
Suppose $\Pi$ is smooth or real-analytic, and suppose a formal coordinate change of $(A\times V, 0)$
linearizes $\Pi$ through degree $k \ge 1$. Then $h(y) = O(|y|^{k+2})$.
\end{Lemma}

\begin{proof}
Apply Lemma~\ref{lem:projection}. Both bivectors vanish at zero, so wedging \eqref{eq:projection} with
itself raises the error order by one and gives
\begin{equation}\label{eq:wedge-nec}
p(a)\det\bigl(\partial_v F_V(a,0)\bigr) = p_2\bigl(F_A(a,0)\bigr) + O(|a|^{k+2}).
\end{equation}
Here $u(a) := \det(\partial_v F_V(a,0))$ is a formal unit with $u(0) = 1$, and $\phi(a) := F_A(a,0)$ is a
formal diffeomorphism of $(A,0)$ with $d_0\phi = I$. If $X = \{0\}$, then $p_2 = 0$ and
\eqref{eq:wedge-nec} directly gives $h = p = O(|y|^{k+2})$.

Assume $X \neq \{0\}$ and write $g(a) := u(a)^{-1} p_2(\phi(a))$, so $p(a) = g(a) + O(|a|^{k+2})$. By the
formal implicit function theorem, the equation $\phi_X(x,y) = 0$ defines a formal graph $x =
\tilde\chi(y)$ with $\tilde\chi(0) = 0$, $d_0\tilde\chi = 0$. On this graph both $g$ and $dg$ vanish,
whence $p(\tilde\chi(y),y) = O(|y|^{k+2})$ and $\partial_x p(\tilde\chi(y),y) = O(|y|^{k+1})$.
Subtracting $\partial_x p(\chi(y),y) = 0$ and using the invertibility of $D^2_{xx} p(0,0)$ yields
$\tilde\chi(y) - \chi(y) = O(|y|^{k+1})$. Since $\partial_x p(\chi(y),y) = 0$, Taylor expansion around
$\chi(y)$ gives
\[
h(y) = p(\chi(y),y) = p(\tilde\chi(y),y) + O\bigl(|\tilde\chi(y)-\chi(y)|^2\bigr) = O(|y|^{k+2}) +
O(|y|^{2k+2}),
\]
which proves the assertion for the given $k$.
\end{proof}

In the following lemma we write $O_j$ for terms vanishing to order at least $j$ in the active
variable $u\in U$; the notation $O_\infty$ denotes an identically zero germ, rather than merely a
flat smooth germ.

\begin{Lemma}[Congruence lift through a singular fibre]\label{lem:lift}
Let $U$ and $K_0$ be finite-dimensional real vector spaces, $\dim V = 4$, and let $\alpha,\beta\colon
(U\times K_0, 0) \to (\Lambda^2 V, 0)$ be smooth \textup{(}resp.\ real-analytic\textup{)} germs vanishing
along $\{0\}\times K_0$, with the same total derivative at $0$ and with common $U$-derivative at $0$
injective.
\begin{enumerate}
\item If $K_0 = \{0\}$ and $q(\beta) - q(\alpha) = O_m$ for some $3 \le m \le \infty$, then there exists
a smooth \textup{(}resp.\ real-analytic\textup{)} germ $C\colon (U,0) \to (\mathrm{SL}(V), I)$ such that
$(\Lambda^2 C)\alpha = \beta + O_{m-1}$.
\item For arbitrary $K_0$, if $q(\beta) = q(\alpha)$ identically near $0$, then there exists a smooth
\textup{(}resp.\ real-analytic\textup{)} germ $C\colon (U\times K_0, 0) \to (\mathrm{SL}(V), I)$ such
that $(\Lambda^2 C)\alpha = \beta$ identically near $0$.
\end{enumerate}
\end{Lemma}

\begin{proof}
If $U = \{0\}$, both germs vanish identically and $C = I$ suffices. Assume $n = \dim U \ge 1$ (so $1 \le
n \le 6$ by injectivity into $\Lambda^2 V \cong \R^6$), and set $z
= \alpha + \beta$, $\delta = \beta - \alpha$. Then $z(0,k) = \delta(0,k) = 0$, $d_0\delta = 0$,
$d_{(0,0),U} z = 2 d_{(0,0),U}\alpha$ is injective, and the symmetry of $b$ gives
\begin{equation}\label{eq:compat}
b(z,\delta) = 2\bigl(q(\beta) - q(\alpha)\bigr).
\end{equation}
We seek a $b$-skew endomorphism $K(t,k)$ of $\Lambda^2 V$, vanishing at $(0,0)$, such that $Kz = \delta$
to the required order. Direct division by $q(z)$ would fail along the null cone of $q$. We construct the
skew operator using independent components of $z$.

Choose linear coordinates on $\Lambda^2 V \cong \R^6$ so that the first $n$ components $t =
(z_1,\dots,z_n)$ of $z$ satisfy $\det(\partial_u t)(0,0) \neq 0$. Then $(t,k)$ are local smooth (resp.\
analytic) coordinates on $(U\times K_0, 0)$ in which $\{u=0\}$ remains $\{t=0\}$. Because the remaining
$6-n$ components of $z$ vanish on $\{t=0\}$, radial integration in $t$ expresses them as $A(t,k)t$ for a
smooth (resp.\ analytic) matrix $A$. The invertible row operation $P(t,k) = \bigl(\begin{smallmatrix} I_n
& 0 \\ -A(t,k) & I_{6-n} \end{smallmatrix}\bigr)$ therefore satisfies $Pz = \binom{t}{0}$ (with the lower
block empty and $P = I_6$ when $n = 6$).

Let $\mathsf{B}$ be the matrix of $b$ in these coordinates and write $P^{-\mathsf{T}}\mathsf{B}\delta =
\binom{f}{g}$ with $f(t,k) \in \R^n$ and $g(t,k) \in \R^{6-n}$. Both $f$ and $g$ vanish on $\{t=0\}$ and
have vanishing total first derivative at $(0,0)$. By \eqref{eq:compat}, the scalar function $r(t,k) :=
t^{\mathsf{T}} f(t,k)$ satisfies $r = O_m$ in case~(1) and $r \equiv 0$ in case~(2). Define
\[
G(t,k) := \int_0^1 D_t g(st,k)\,ds, \qquad
J_{11}(t,k) := \int_0^1 s\bigl(D_t f(st,k) - D_t f(st,k)^{\mathsf{T}}\bigr)\,ds,
\]
and assemble the skew-symmetric matrix $J = \bigl(\begin{smallmatrix} J_{11} & -G^{\mathsf{T}} \\ G & 0
\end{smallmatrix}\bigr)$. Both integrals preserve smoothness and real-analyticity (by termwise
integration on a polydisc) and vanish at $(0,0)$ because $d_0\delta = 0$. Clearly $G(t,k)t = g(t,k) -
g(0,k) = g(t,k)$. For the upper block, differentiating $t^{\mathsf{T}} f(t,k) = r(t,k)$ in $t$ gives
$f(t,k) + D_t f(t,k)^{\mathsf{T}} t = \nabla_t r(t,k)$. Replacing $t$ by $st$ yields
\[
s\bigl(D_t f(st,k) - D_t f(st,k)^{\mathsf{T}}\bigr)t = \frac{d}{ds}\bigl(s f(st,k)\bigr) - \nabla_t r(st,k).
\]
Integrating over $s \in [0,1]$ gives
\[
J_{11}(t,k)t = f(t,k) - \int_0^1 \nabla_t r(st,k)\,ds.
\]
In case~(2), $r \equiv 0$, so $J_{11} t = f$ identically. In case~(1), $r = O_m$ implies $\nabla_t r =
O_{m-1}$, so $J_{11} t = f + O_{m-1}$. Setting $K = \mathsf{B}^{-1} P^{\mathsf{T}} J P$ yields a $b$-skew
operator with $K(0,0) = 0$ and $Kz = \delta$ modulo $O_{m-1}$ (or identically in case~(2)).

Near the origin, the Cayley transform $T_K := (I - K)^{-1}(I + K)$ lies in $\mathrm{SO}(b)$, equals $I$
at $(0,0)$, and satisfies $T_K \alpha = \beta$ modulo $O_{m-1}$ (or identically) because $(I-K)\beta =
(I+K)\alpha + O_{m-1}$.

Finally, the exterior-square homomorphism $\Lambda^2\colon\mathrm{SL}(V)\to\mathrm{SO}(b)$ is
real-analytic: preservation of the volume element implies preservation of $b$, and the determinant
on $\Lambda^2 V$ is $(\det C)^3=1$. Its differential at $I$ sends $X$ to the induced exterior
derivation. If this derivation vanishes on every decomposable wedge $v_1\wedge v_2$, then
$Xv_1\wedge v_2+v_1\wedge Xv_2=0$. For independent $v_1,v_2$, comparison in the exterior square of a
basis extending them shows that $X$ preserves their two-plane. It therefore preserves every line,
by intersecting two-planes containing the line. A linear map with this property is scalar; its
exterior derivation is twice that scalar, so $X=0$. Since $\dim\mathfrak{sl}(V) = 15 =
\dim\mathfrak{so}(b)$, the inverse
function theorem lifts $T_K$ near $I$ to the required smooth (resp.\ real-analytic) germ $C\colon
(U\times K_0, 0) \to (\mathrm{SL}(V), I)$.
\end{proof}

\subsection{Proof of the Pfaffian criterion}

\begin{proof}[Proof of Theorem~\ref{thm:clean}]
We first prove necessity. For a smooth linearization $F = (F_A, F_V)$ normalized to $d_0 F = I$, the
exact identity \eqref{eq:wedge-nec} reads $p(a)u(a) = p_2(\phi(a))$ with $u(0) = 1$ and $d_0\phi = I$.
If $X = \{0\}$, then $p_2 = 0$ forces $p = 0$ near $0$, which is Morse--Bott. Otherwise, passing to
$\tilde{a} = \phi(a) = (\tilde{x},\tilde{y})$ writes $p = u_1(\tilde{x},\tilde{y})
p_2(\tilde{x})$ for a positive smooth unit $u_1$. Absorbing $\sqrt{u_1}$ into the $\tilde{x}$-coordinates
puts $p$ into the quadratic form $p_2$, so $p$ is Morse--Bott at $0$.

For cleanness, \eqref{eq:projection} identifies $Z$ with $\phi^{-1}(\ker L)$, since $D$ is invertible.

For analytic data, even a formal equivalence forces the Taylor series of $h$ to vanish by
Lemma~\ref{lem:necessary}, so $h=0$. To see cleanness let $K_0=\ker L$ and split off a complement. The
formal parametrization $\phi^{-1}(k)$, $k\in K_0$, is a zero sheet by \eqref{eq:projection}. Its
projection to $K_0$ has identity derivative, so we can write the sheet as a formal graph over $K_0$.
Choose $\rank L$ independent component equations of $\Pi$. Their common zero set is, by the analytic
implicit function theorem, a unique analytic graph over $K_0$ near $0$. Its Taylor series must be the
formal graph just found, by uniqueness in the formal implicit function theorem. Every remaining component
of $\Pi$ vanishes to all orders on this analytic graph and hence vanishes on it by analyticity. Thus the
graph is a zero sheet and $Z$ is clean. Smooth equivalence implies formal equivalence by taking Taylor
series.

Conversely, assume cleanness of $Z$ and the Morse--Bott property of $p$ (in either category). By
Lemma~\ref{lem:splitting}, an initial base diffeomorphism tangent to the identity puts $p(x,y) = p_2(x)$,
where $A = X\oplus Y$ and $Y = \rad p_2$. Whenever $\Pi = 0$, one has $dp = b(\Pi, d\Pi) = 0$, so $Z$ is
contained in the critical manifold $\{x = 0\} = Y$.

Since $\ker L \subset Y$, split $Y = Y_1 \oplus \ker L$, write $Z$ inside $Y$ as a graph $y_1 =
\varphi(k)$ ($k \in \ker L$, $\varphi(0) = 0$, $d_0\varphi = 0$), and apply $(x,y_1,k) \mapsto (x, y_1 -
\varphi(k), k)$. This preserves $p_2(x)$ and has identity derivative. Setting $U = X\oplus Y_1$ and $K_0
= \ker L$, the transformed bivector $\alpha$ and the linear model $\beta(u,k) = L(u)$ both vanish on
$\{0\}\times K_0$, agree to first order at $0$, have injective $U$-derivative at $0$, and satisfy
$q(\alpha) = q(\beta) = p_2(x)$. Lemma~\ref{lem:lift}(2) produces $C(u,k) \in \mathrm{SL}(V)$ with
$(\Lambda^2 C)\alpha = \beta$. Because $(u,k,v) \mapsto (u,k,C(u,k)v)$ acts on vertical bivectors solely
through its vertical derivative, composing with the two base maps yields the required smooth (resp.\
analytic) linearization.
\end{proof}

For an arbitrary formal family the same proof uses a formal zero sheet tangent to $\ker L$ and vanishing
of the reduced critical value as a power series. Here a formal zero sheet means a formal graph over $\ker
L$ on which every component of $\Pi$ vanishes. Necessity follows from the formal inverse map and
Lemma~\ref{lem:necessary}. For sufficiency the formal implicit function theorem, binomial series, and
Cayley transform give the corresponding formal coordinate changes. The radial integrals in
Lemma~\ref{lem:lift} act on each monomial in $t$ by division by its degree plus one (or plus two for the
integral weighted by $s$), so the lift holds in the formal power-series ring. In the analytic case the
formal sheet agrees with the Taylor series of the analytic implicit graph and the formal critical value
is the series of an analytic germ.

Neither of the two geometric conditions in Theorem~\ref{thm:clean} can be omitted. The analytic family
$\Pi(t) = t^2 e_1\wedge e_2$ has
identically zero Pfaffian (hence Morse--Bott) but is not clean and is not linearizable. In the smooth
category, formal linearizability does not imply smooth linearizability: with $\epsilon(y) = e^{-1/y^2}$
($y \neq 0$) and $\epsilon(0) = 0$, the smooth family
\[
\Pi(x,y) = x\,e_1\wedge e_2 + y\,e_1\wedge e_3 + \epsilon(y)\,e_2\wedge e_4
\]
has a clean zero at $(0,0)$ and coincides with its linear part to all formal orders, yet its linear part
has rank at most two everywhere while $p(x,y) = -y\epsilon(y)$ produces rank four arbitrarily close to
the origin.
\section{The first obstruction for multiplicative families}\label{sec:orders}

We return to the flat group. The midpoint formula removes the passive base variables exactly and
restricts the scalar normal form to two moving frequencies.

\begin{Theorem}[Vertical multiplicative tensors]\label{thm:vertical}
Let $G$ satisfy the hypotheses of Theorem~\ref{thm:main}, with $\dim V=4$, $\xi(V)=0$, and
$\xi(A)\subset\Lambda^2V$. Here the word vertical refers to these conditions in the Milnor splitting.
Write $p$ for the midpoint Pfaffian. Formal, smooth local, and analytic local Poisson linearizability at
the identity are equivalent to $p$ being Morse--Bott at the origin. If the reduced critical value $h$ has
finite order $m$ (the degree of its first nonzero homogeneous term), there is an analytic coordinate
change giving linearity through degree $m-2$. No formal
change of coordinates gives linearity through degree $m-1$.
\end{Theorem}

\begin{proof}
Assume $\dim V = 4$, $\xi(V) = 0$, and $\xi(A) \subset \Lambda^2 V$. Then the transpose bracket on
$\dualalg$ takes values in central $A^*$, so co-Jacobi holds automatically for any such cocycle. Since
$\eta(V) = 0$ and $S_v$ kills $\Lambda^2 V$, Theorem~\ref{thm:main} (or \eqref{eq:groupcoc} and
\eqref{eq:pull}) gives the real-analytic vertical family
\begin{equation}\label{eq:vert-int}
\Pi(a) = \int_{-1/2}^{1/2} e^{sB_a} L(a)\,ds, \qquad L(a) = \xi(a).
\end{equation}
If $k \in \ker L$, then \eqref{eq:cocycle} yields $B_k L(a) = B_a L(k) = 0$ for all $a \in A$, so
commuting rotations give $\Pi(a+k) = \Pi(a)$. Thus $\Pi$ depends solely on a complement $U$ of $\ker L$,
on which $L|_U$ is injective. Since $\Pi|_U$ has injective derivative at $0$, its zero locus is clean
near $0$. Theorem~\ref{thm:clean}(2) therefore establishes the equivalence.

By the complement argument after Lemma~\ref{lem:splitting}, we may compute $h$ on the effective base $U$
(equivalently, leave $\ker L$ as passive radical variables). Apply Lemma~\ref{lem:splitting} on $U$ to
obtain $p(a) = p_2(\psi(a)) + h(y)$ with $m = \ord h < \infty$. Setting $\alpha = \Pi|_U$ and $\beta =
L\circ\psi|_U$ gives $q(\beta) - q(\alpha) = -h = O_m$. Lemma~\ref{lem:lift}(1) (with $K_0 = \{0\}$)
yields an analytic germ $C\colon (U,0) \to (\mathrm{SL}(V),I)$ satisfying $(\Lambda^2 C)\Pi = L\circ\psi
+ O_{m-1}$. Extending trivially on $\ker L$, the analytic local diffeomorphism $(a,v) \mapsto (\psi(a),
C(a)v)$ linearizes $\Pi$ through degree $m-2$. Conversely, Lemma~\ref{lem:necessary} excludes any formal
linearization through degree $m-1$.
\end{proof}

\begin{Corollary}[Explicit cubic obstruction test]\label{cor:quartic}
Under the hypotheses of Theorem~\ref{thm:vertical},
\[
[Q_3] = 0 \in H^2(\dualalg, S^3\dualalg)
\quad\Longleftrightarrow\quad
L(a)\wedge M(a,a,a) = 0 \quad\text{for all } a \in \rad p_2.
\]
\end{Corollary}

\begin{proof}
Since $\Pi$ in \eqref{eq:vert-int} is odd, $p$ is even. Uniqueness of the stationary graph makes $\chi$
odd, so it starts in degree at least three and $h$ is even. The quartic part of $h$ on $Y = \rad p_2$
therefore coincides with the restriction $p_4|_Y$. Squaring $\Pi = L + Q_3 + O_5$ with $Q_3(a) =
M(a,a,a)/24$ gives $p_4(a)\Omega = L(a)\wedge M(a,a,a)/24$. If $p_4|_Y \neq 0$, then $\ord h = 4$ and
Theorem~\ref{thm:vertical} rules out degree-three linearization, so $[Q_3] \neq 0$ by
Proposition~\ref{prop:cubic}. If $p_4|_Y = 0$, then $\ord h \ge 6$ (or $h = 0$), so
Theorem~\ref{thm:vertical} yields linearization through degree four and hence $[Q_3] = 0$.
\end{proof}

The test involves $L$ as well as $M$. The next result uses the constraints on $p$ imposed by the
four-dimensional rotation representation.

\begin{Theorem}[Bound on the first obstructed degree]\label{thm:order}
Under the hypotheses of Theorem~\ref{thm:vertical}, the reduced critical value either vanishes
identically or has order four or six. Consequently formal linearizability through degree five implies
local analytic linearizability. Both obstructed degrees, three and five, are attained on the double
Euclidean motion algebra.
\end{Theorem}

\begin{proof}
Choose an orthogonal decomposition of $V$ into oriented rotation planes with nonzero frequencies
$\lambda_1,\lambda_2\in A^*$, using simultaneous diagonalization of the commuting skew-adjoint
operators (also when a frequency is repeated). Write $\sigma=\lambda_1+\lambda_2$ and
$\theta=\lambda_1-\lambda_2$. Take oriented orthonormal bases $(e_i,f_i)$ on the planes with
$D_a e_i=\lambda_i(a)f_i$, $D_a f_i=-\lambda_i(a)e_i$, and choose
$\Omega=e_1\wedge f_1\wedge e_2\wedge f_2$; changing the initial volume rescales the Pfaffian by a
nonzero constant and does not affect its reduced order. The area bivectors $\omega_i=e_i\wedge f_i$
are fixed. The mixed wedges split into real planes of frequencies $\sigma$ and $\theta$, with respective
bases
\[
 w_\pm=e_1\wedge e_2\mp f_1\wedge f_2,\qquad
 u_\pm=f_1\wedge e_2\pm e_1\wedge f_2.
\]
The exterior derivation gives $B_aw_+=\sigma(a)u_+$, $B_au_+=-\sigma(a)w_+$ and the corresponding
identities with $\theta$ for the minus sign. Direct exterior multiplication gives
$q(w_+)=q(u_+)=1$ and $q(w_-)=q(u_-)=-1$, with $b(w_\pm,u_\pm)=0$.
Wedge products between the two planes, and between either plane and the area bivectors, vanish.
Thus $q$ is positive definite on the first mixed plane and negative definite on the second,
including when a mixed plane is fixed. Equation~\eqref{eq:intro-defect} gives
\begin{equation}\label{eq:two_freq}
 p=q_0+4c_+\sin^2(\sigma/2)-4c_-\sin^2(\theta/2),\qquad
 p_2=q_0+c_+\sigma^2-c_-\theta^2 ,
\end{equation}
where $c_+,c_-\ge 0$. A frequency that vanishes identically contributes to $q_0$ and has coefficient zero
in the sine terms. For a moving bivector $r$ in either plane the midpoint tensor has moving component
$2\sin(\lambda/2)Jr$, with $J^2=-I$ the plane rotation generator. This gives the stated signs and
constants. In particular, if both sine terms occur, neither frequency vanishes identically, even when
they are proportional. The fixed subspace in this case is spanned by the two areas, so $q_0=\ell_1\ell_2$
for real linear forms $\ell_i$. Its rank is at most two and its positive and negative indices are at most
one.

Let $Y=\rad p_2$, and suppose the quartic part of $h$ vanishes. If every frequency with positive
coefficient vanishes on $Y$, the nonlinear part depends only on a complement of $Y$. Then the critical
graph is $x=0$ and $h=0$. This covers the case of at most one sine term, since its quartic restriction
can vanish only if the active frequency vanishes on $Y$. In the remaining case both coefficients are
positive and
\[
 \theta|_Y=t\,\sigma|_Y,\qquad \sigma|_Y\ne0,\qquad
 c_+=c_-t^4,\qquad t\ne0 .
\]
Here the proportionality follows by factoring the identity $c_+\sigma^4=c_-\theta^4$ of polynomials on
$Y$, or by comparing the kernels of the two linear forms.

Choose a complement $X$ of $Y$ inside $\ker\sigma$. This is possible since $\sigma|_Y\ne0$, and the
complement argument after Lemma~\ref{lem:splitting} lets us use this splitting for the computation. Write
$s=\sigma|_Y$, $\ell=\theta|_X$, $c=c_-$, and $p_2(x+y)=x^{\mathsf T}H x$ for a nonsingular symmetric
matrix $H$ on $X$. Set $b_0=\ell H^{-1}\ell^{\mathsf T}$, with $b_0=0$ if $X=0$.

To compute the next reduced term, use
\[
 4\sin^2(z/2)=z^2-\frac{z^4}{12}+\frac{z^6}{360}+O(z^8).
\]
In the chosen splitting, $\sigma=s$ and $\theta=ts+\ell x$, so
\[
 p_4(x,y)=\frac{c}{12}\bigl((ts+\ell x)^4-t^4s^4\bigr),\qquad
 p_6(0,y)=\frac{ct^4(1-t^2)}{360}s^6.
\]
Put $g_3(y)=\partial_xp_4(0,y)^{\mathsf T}=ct^3s^3\ell^{\mathsf T}/3$.
As $p$ is even, its stationary graph $x=\chi(y)$ is odd; since it is tangent to $Y$, its leading
term is $\chi_3=-\frac12 H^{-1}g_3$. Through degree six, the contribution of the displacement is
$\chi_3^{\mathsf T}H\chi_3+g_3^{\mathsf T}\chi_3=-\frac14g_3^{\mathsf T}H^{-1}g_3$.
The other terms have degree at least eight, and therefore
\begin{equation}\label{eq:reduced_six}
 h_6=\left(\frac{ct^4(1-t^2)}{360}-\frac{c^2t^6}{36}b_0\right)s^6 .
\end{equation}

If $t^2\ne1$, choose $y_0\in Y$ with $s(y_0)=1$. On $\R y_0\oplus X$, the matrix of
$q_0=p_2-c_+\sigma^2+c_-\theta^2$ has first diagonal entry $ct^2(1-t^2)$ and Schur complement
\[
 H-\frac{ct^2}{1-t^2}\,\ell^{\mathsf T}\ell .
\]
If \eqref{eq:reduced_six} vanishes then $ct^2 b_0/(1-t^2)=1/10$. The determinant lemma makes the
complement invertible, so the rank bound on $q_0$ gives $\dim X\le1$. The equation for $b_0$ excludes
$X=0$. In dimension one, $b_0=\ell^2/H\ne0$ has the sign of $H$, so the equality
$ct^2b_0/(1-t^2)=1/10$ forces $H$ to have the sign of $1-t^2$. The Schur complement is then
$9H/10$, and the first diagonal entry $ct^2(1-t^2)$ has the same sign. By congruence with the
block-diagonal Schur form, the restriction of $q_0$ is definite in dimension two, impossible
for a product of two real linear forms. Hence
$h_6\ne0$.

If $t^2=1$ and $h_6=0$, then $b_0=0$. Write the full nonlinear part of $p$ as
\[
 F(s,\ell x),\qquad F(s,u)=c\bigl(f(s)-f(ts+u)\bigr),\quad
 f(z)=4\sin^2(z/2)-z^2 .
\]
Evenness gives $F(s,0)=0$. Put $n=H^{-1}\ell^{\mathsf T}$ (zero when $X=0$). Since
$\partial_uF(s,0)=-c\,f'(ts)=O(s^3)$, the graph $x=-\tfrac12\partial_uF(s,0)n$ vanishes to third
order at $0$ and satisfies $\ell x=0$, $\partial_xp=0$, and $x^{\mathsf T}H x=0$ because $\ell n=0$.
Its critical value is zero. Uniqueness of the transverse critical graph proves $h=0$. These
arguments exhaust the vanishing quartic cases. Example~\ref{ex:fifth} and Theorem~\ref{thm:phase} attain
orders six and four, respectively.
\end{proof}

\section{Six-dimensional examples and sharp transitions}\label{sec:examples}

Let $(s_i,e_i,f_i)$ ($i=1,2$) be orthonormal bases of the factors of $\g=\ee\oplus\ee$, with
$[s_i,e_i]=f_i$ and $[s_i,f_i]=-e_i$. Put $\omega_i=e_i\wedge f_i$ and $\Omega=\omega_1\wedge\omega_2$.
For $a = h_1 s_1 + h_2 s_2 \in A$, introduce the rotated base coordinates
\[
\sigma = h_1 + h_2, \qquad \theta = h_1 - h_2,
\]
and the vertical bivectors
\[
w_\pm = e_1\wedge e_2 \mp f_1\wedge f_2, \qquad u_\pm = f_1\wedge e_2 \pm e_1\wedge f_2.
\]
These are the two weight planes of \eqref{eq:two_freq}. The exterior derivation shows that $(w_+, u_+)$
and $(w_-, u_-)$ rotate with weights $\sigma$ and $\theta$:
\[
B_a w_+ = \sigma u_+, \qquad B_a u_+ = -\sigma w_+, \qquad
B_a w_- = \theta u_-, \qquad B_a u_- = -\theta w_-.
\]
Moreover, $q(u_+) = 1$, $q(u_-) = -1$, $b(u_+, u_-) = 0$, and $b(\omega_i, u_\pm) = 0$. For any linear
forms $\ell_1,\ell_2$ on $A$ and constants $\beta_+,\beta_- \in \R$, put $\eta(a) = \ell_1(a)\omega_1 +
\ell_2(a)\omega_2$, $\eta(V) = 0$, $r = \beta_+ w_+ + \beta_- w_-$, and $\xi = \eta + \delta_r$. This
satisfies the hypotheses of Theorem~\ref{thm:vertical}, and \eqref{eq:intro-defect} yields
\begin{equation}\label{eq:pencil}
\begin{aligned}
\Pi(a) &= \ell_1(a)\omega_1 + \ell_2(a)\omega_2 + 2\beta_+\sin(\sigma/2) u_+ + 2\beta_-\sin(\theta/2) u_-, \\
p(a) &= \ell_1(a)\ell_2(a) + 4\beta_+^2\sin^2(\sigma/2) - 4\beta_-^2\sin^2(\theta/2).
\end{aligned}
\end{equation}

\subsection{A removable cubic followed by a fifth-order obstruction}

\begin{figure}[tb]
\centering
\begin{tikzpicture}
\begin{axis}[
  width=.73\linewidth,height=5.5cm,
  axis lines=box,xmin=-3.3,xmax=1.05,ymin=-2.65,ymax=2.45,
  xlabel={$\zeta$},ylabel={$\zeta^2+\frac83\zeta-\frac{2}{15}$},
  xtick={-3,-2,-1,0,1},ytick={-2,-1,0,1,2},
  tick align=outside,tick label style={font=\footnotesize},
  label style={font=\footnotesize},axis line style={black!70},
  every axis plot/.append style={no marks}]
\addplot[black!45,thin] coordinates {(-3.3,0) (1.05,0)};
\addplot[black,thick,domain=-3.3:1.05,samples=181] {x*x+8*x/3-2/15};
\addplot[black!65,densely dashed] coordinates {({-4/3},0) ({-4/3},{-86/45}) (0,{-86/45})};
\addplot[only marks,mark=*,mark size=1.5pt,black] coordinates {({-4/3},{-86/45}) (0,{-2/15})};
\node[font=\footnotesize,anchor=north east,inner sep=3pt] at (axis cs:{-4/3},{-86/45}) {$(-4/3,-86/45)$};
\node[font=\footnotesize,anchor=south east,inner sep=4pt] at (axis cs:0,{-2/15}) {$(0,-2/15)$};
\end{axis}
\end{tikzpicture}
\caption{The limiting rescaled Pfaffian in Example~\ref{ex:fifth},
$\lim_{\sigma\to0}\sigma^{-6}p(\sigma,2\sigma+\sigma^3\zeta)=\zeta^2+8\zeta/3-2/15$.
The value at $\zeta=0$ is the contribution on the linear radical, and the minimum $-86/45$ is the
leading reduced critical coefficient. The dashed guides mark the displacement to the stationary point.}
\label{fig:critical}
\end{figure}
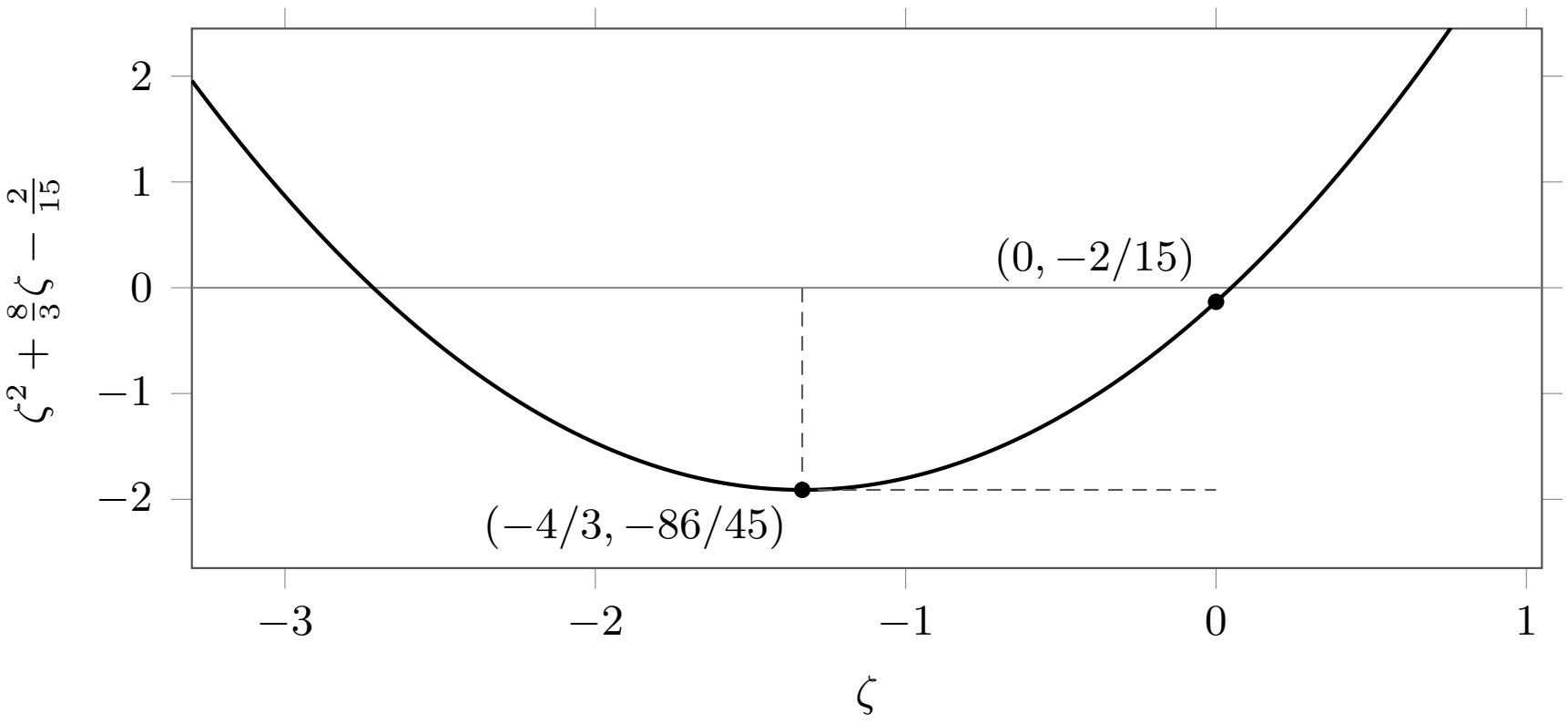

\begin{Example}[A fifth-order obstruction]\label{ex:fifth}
In \eqref{eq:pencil}, choose $\beta_+ = 4$, $\beta_- = 1$, and
\[
\ell_1 = \sqrt{2}\bigl(\theta - (1+\sqrt{7})\sigma\bigr), \qquad
\ell_2 = \sqrt{2}\bigl(\theta - (1-\sqrt{7})\sigma\bigr).
\]
Then $\ell_1\ell_2 = 2\theta^2 - 4\sigma\theta - 12\sigma^2$, so the quadratic part of the Pfaffian is
$p_2 = (\theta - 2\sigma)^2$. Setting $\tau = \theta - 2\sigma$, Taylor expansion of \eqref{eq:pencil}
yields
\[
p(\sigma,\theta) = \tau^2 + \frac{\theta^4 - 16\sigma^4}{12} + \frac{16\sigma^6 - \theta^6}{360} + O(8).
\]
Along the radical $\{\tau = 0\}$ (where $\theta = 2\sigma$), the quartic term vanishes identically, so
$[Q_3] = 0$ by Corollary~\ref{cor:quartic}. However, its normal derivative along $\{\tau = 0\}$ is
$\partial_\tau p_4|_{\tau=0} = \frac83\sigma^3 \neq 0$. Solving $\partial_\tau p = 0$ gives the
stationary graph
\[
\tau(\sigma) = -\frac{4}{3}\sigma^3 + O(\sigma^5),
\]
and substituting into $p$ gives the reduced critical value
\[
h(\sigma) = \Bigl(-\frac{2}{15} - \frac{16}{9}\Bigr)\sigma^6 + O(\sigma^8) = -\frac{86}{45}\sigma^6 +
O(\sigma^8).
\]
Here $-\frac{2}{15}\sigma^6$ comes from restricting $p_6$ to the original radical $\{\tau = 0\}$, while
$-\frac{16}{9}\sigma^6$ comes from the displacement of the stationary graph (Figure~\ref{fig:critical}).
By Theorem~\ref{thm:vertical}, $(G,\pi_G)$ admits a local analytic linearization through degree four, yet
admits no formal linearization through degree five even if the change of coordinates mixes all six
variables.
\end{Example}

\subsection{Local and global linearization across the threshold}
In \eqref{eq:pencil}, take $\eta=R$, with $R(s_1)=-\omega_2$, $R(s_2)=\omega_1$ and $R(V)=0$. Thus
$\ell_1=(\sigma-\theta)/2$, $\ell_2=-(\sigma+\theta)/2$. The parameter $d\in\R$ is the coefficient of the
mixed wedge $w_-=e_1\wedge e_2+f_1\wedge f_2$ in the primitive. Hence $r=dw_-$, $\beta_+=0$, and
$\beta_-=d$. Denote the resulting cobracket by $E_d = R + \delta_{dw_-}$. Its Pfaffian and quadratic part
are
\begin{equation}\label{eq:phase}
4p(\sigma,\theta) = -\sigma^2 + \theta^2 - 16d^2\sin^2(\theta/2), \qquad
4p_2(\sigma,\theta) = -\sigma^2 + (1 - 4d^2)\theta^2.
\end{equation}
For $d\neq0$, $M(s_1,s_1,s_1)=-d u_-\neq0$. Since $E_d(V)=0$, changing the complement by a translation
leaves its horizontal cobracket values unchanged. Proposition~\ref{prop:metric} shows that no flat
left-invariant metric eliminates the dual metacurvature.

\begin{Theorem}[Classification across the threshold $|d| = \frac12$]\label{thm:phase}
For the family $E_d$ on $\ee \oplus \ee$:
\begin{enumerate}
\item If $|d| < \frac12$, there exists a global real-analytic Poisson diffeomorphism $(G,\pi_{E_d}) \to
(\g, P_{E_d})$ tangent to the identity at the unit \textup{(}reducing to $\Phi^{-1}$ at $d =
0$\textup{)}.
\item If $|d| = \frac12$, the cubic cohomology class $[Q_3] \in H^2(\dualalg,S^3\dualalg)$ is nonzero, so
no formal linearization exists at the unit.
\item If $|d| > \frac12$, there exists a local real-analytic linearization at the unit, but no global
smooth Poisson diffeomorphism to the linear model.
\end{enumerate}
\end{Theorem}

\begin{proof}
For $|d| \neq \frac12$, $p_2$ in \eqref{eq:phase} is nondegenerate, so $h = 0$ and
Theorem~\ref{thm:vertical} immediately yields local analytic linearization. At $|d| = \frac12$, we have
$4p = -\sigma^2 + \frac{1}{12}\theta^4 + O(\theta^6)$, so $\rad p_2 = \{\sigma = 0\}$ and $p_4$ is
nonzero there. Corollary~\ref{cor:quartic} gives $[Q_3] \neq 0$ and rules out formal linearization.

For the global obstruction when $|d| > \frac12$, note that the diagonal $\omega_1,\omega_2$ components of
both $\Pi$ and $P_{E_d}$ vanish simultaneously only over $(\sigma,\theta) = (0,0)$, which is the sole
rank-zero fibre. Away from $(0,0)$, rank two is equivalent to vanishing Pfaffian. For $|d| > \frac12$,
$p_2 < 0$ everywhere away from $(0,0)$, so $P_{E_d}$ has no rank-two locus. By contrast, $4p(0,\theta) =
\theta^2 - 16d^2\sin^2(\theta/2)$ is negative for small $\theta > 0$ and equals $4\pi^2 > 0$ at $\theta =
2\pi$, so $\pi_{E_d}$ acquires a nonempty rank-two stratum. Since Poisson diffeomorphisms preserve rank,
no global equivalence exists.

It remains to construct the global analytic linearization for $|d| < \frac12$. In the ordered vertical
basis $(e_1,f_1,e_2,f_2)$ with the convention $\Pi = \sum_{i<j} M_{ij}\partial_i\wedge\partial_j$, put
\[
J = \begin{pmatrix} 0 & 1 \\ -1 & 0 \end{pmatrix}, \qquad
D = \begin{pmatrix} 1 & 0 \\ 0 & -1 \end{pmatrix}, \qquad
H(s) = \begin{pmatrix} 1 & s \\ s & 1 \end{pmatrix}.
\]
The skew matrix of $\Pi$ is $\frac12(\sigma D - \theta H(s(\theta)))\otimes J$, where $s(\theta) =
2d\sinc(\theta/2)$ (where $\sinc t=\sin(t)/t$ for $t\ne0$ and $\sinc 0=1$), and that of $P_{E_d}$
replaces $s(\theta)$ by $s_0 = 2d$. Since $|s(\theta)| \le |s_0| < 1$ on all of $\R$, define globally the
real-analytic functions
\[
\begin{aligned}
 \gamma(\theta)&=\tfrac12\bigl(\operatorname{arctanh}s_0-\operatorname{arctanh}s(\theta)\bigr),\\
 C(\theta)&=\begin{pmatrix}\cosh\gamma&\sinh\gamma\\\sinh\gamma&\cosh\gamma\end{pmatrix},\qquad
 \mu(\theta)=\sqrt{\frac{1-s(\theta)^2}{1-s_0^2}}.
\end{aligned}
\]
Direct multiplication gives $C D C^{\mathsf{T}} = D$, while the diagonal and off-diagonal entries of $C
H(s) C^{\mathsf{T}}$ are $\cosh(2\gamma) + s\sinh(2\gamma) > 0$ and $\sinh(2\gamma) + s\cosh(2\gamma)$,
with off-diagonal to diagonal ratio $\tanh(2\gamma+\operatorname{arctanh}s)=s_0$. Taking determinants
gives $C H(s) C^{\mathsf{T}} = \mu H(s_0)$. Consequently, setting $F(\theta) = \theta\mu(\theta)$, the
map
\[
\Psi(\sigma,\theta,v) = \bigl(\sigma,\, F(\theta),\, (C(\theta)\otimes I_2)v\bigr)
\]
pushes $\Pi$ forward to $P_{E_d}$ (i.e., $\Psi_*(\Phi^*\pi_{E_d}) = P_{E_d}$). Because
\[
F(\theta)^2 = \frac{\theta^2 - 16d^2\sin^2(\theta/2)}{1 - 4d^2}, \qquad
\frac{d}{d\theta}F(\theta)^2 = \frac{2\theta - 8d^2\sin\theta}{1 - 4d^2},
\]
and $|\sin\theta| \le |\theta|$ with $4d^2 < 1$, we have $F'(\theta) > 0$ for all $\theta \neq 0$, $F'(0)
= 1$, and $|F(\theta)| \ge |\theta|$. Thus $F\colon \R \to \R$ is a global real-analytic diffeomorphism,
and $\Psi\circ\Phi^{-1}$ is the required global real-analytic Poisson diffeomorphism tangent to the
identity at $e_G$.
\end{proof}

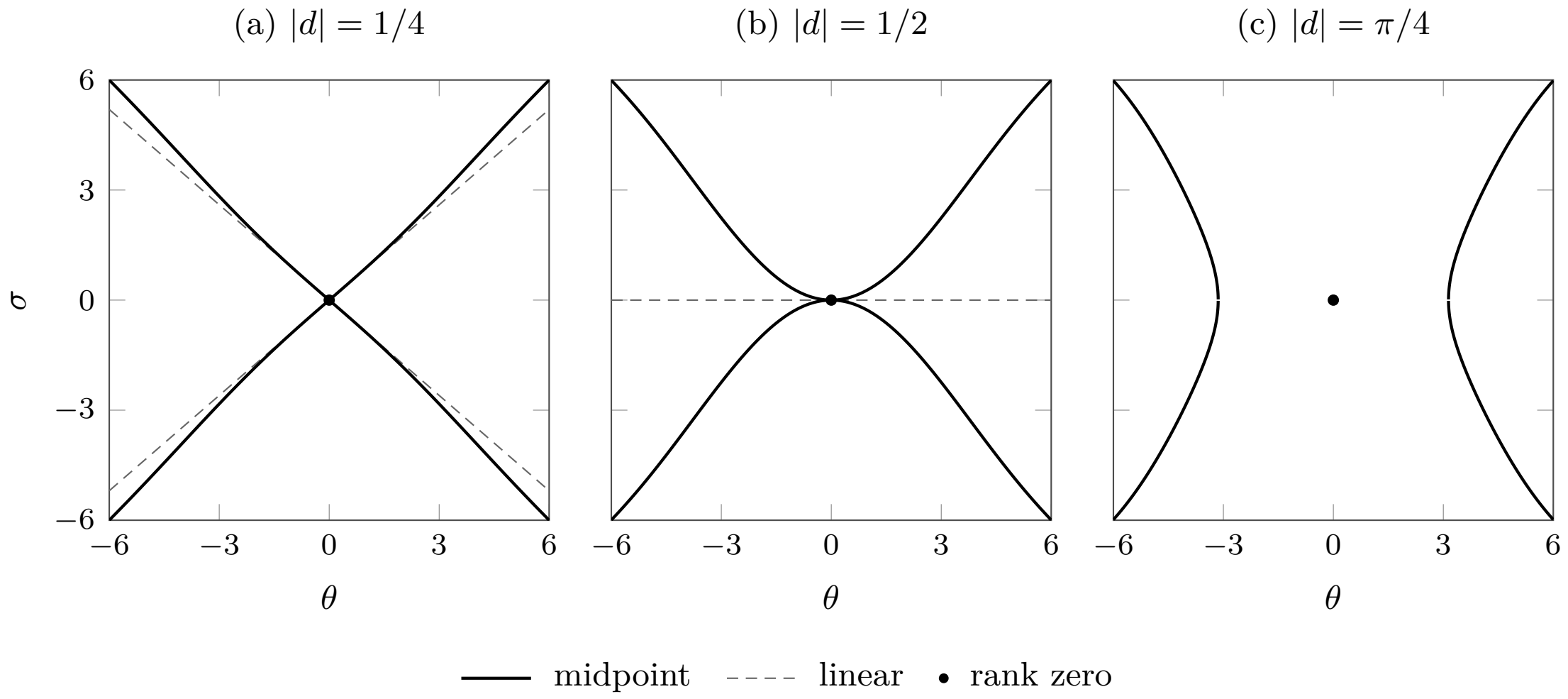
\begin{figure}[tb]
\centering
\begin{tikzpicture}
\begin{groupplot}[
  group style={group size=3 by 1,horizontal sep=5.8mm},
  width=.263\linewidth,height=.263\linewidth,
  scale only axis,axis equal image,
  xmin=-6,xmax=6,ymin=-6,ymax=6,
  axis lines=box,axis line style={black!70},
  xtick={-6,-3,0,3,6},ytick={-6,-3,0,3,6},
  tick align=inside,tick label style={font=\scriptsize},
  title style={font=\footnotesize},xlabel={$\theta$},
  xlabel style={font=\footnotesize},
  every axis plot/.append style={no marks}]
\nextgroupplot[title={(a) $|d|=1/4$},ylabel={$\sigma$},ylabel style={font=\footnotesize}]
\addplot[black!60,densely dashed,domain=-6:6] {sqrt(3)*x/2};
\addplot[black!60,densely dashed,domain=-6:6] {-sqrt(3)*x/2};
\addplot[black,thick,domain=-6:6,samples=201] {sign(x)*sqrt(max(0,x*x-sin(deg(x/2))^2))};
\addplot[black,thick,domain=-6:6,samples=201] {-sign(x)*sqrt(max(0,x*x-sin(deg(x/2))^2))};
\addplot[only marks,mark=*,mark size=1.3pt,black] coordinates {(0,0)};
\nextgroupplot[title={(b) $|d|=1/2$},yticklabels=\empty]
\addplot[black!60,densely dashed,domain=-6:6] {0};
\addplot[black,thick,domain=-6:6,samples=201] {sqrt(max(0,x*x-4*sin(deg(x/2))^2))};
\addplot[black,thick,domain=-6:6,samples=201] {-sqrt(max(0,x*x-4*sin(deg(x/2))^2))};
\addplot[only marks,mark=*,mark size=1.3pt,black] coordinates {(0,0)};
\nextgroupplot[title={(c) $|d|=\pi/4$},yticklabels=\empty]
\pgfplotsinvokeforeach{-1,1}{
  \addplot[black,thick,domain=0:1,samples=101,variable=\t]
    ({#1*(pi+(6-pi)*\t^2)},
     {sqrt(max(0,(pi+(6-pi)*\t^2)^2-pi^2*sin(deg((pi+(6-pi)*\t^2)/2))^2))});
  \addplot[black,thick,domain=0:1,samples=101,variable=\t]
    ({#1*(pi+(6-pi)*\t^2)},
     {-sqrt(max(0,(pi+(6-pi)*\t^2)^2-pi^2*sin(deg((pi+(6-pi)*\t^2)/2))^2))});
}
\addplot[only marks,mark=*,mark size=1.3pt,black] coordinates {(0,0)};
\end{groupplot}
\end{tikzpicture}

\smallskip
{\footnotesize
\tikz[baseline=-.5ex]{\draw[black,thick] (0,0)--(.65,0);}\; midpoint\quad
\tikz[baseline=-.5ex]{\draw[black!60,densely dashed] (0,0)--(.65,0);}\; linear\quad
\tikz[baseline=-.5ex]{\fill[black] (0,0) circle (1.3pt);}\; rank zero}
\caption{Pfaffian zero sets for \eqref{eq:phase} in $|\theta|,|\sigma|\le6$.
The solid curves satisfy $\sigma^2=\theta^2-16d^2\sin^2(\theta/2)$; the dashed lines satisfy
$\sigma^2=(1-4d^2)\theta^2$ when there are nonzero solutions. The origin represents the common
rank-zero fibre; all other points of the plotted sets correspond to rank two. In (a) both loci have
transverse crossings. In (b) the nonlinear branches are tangent at the origin, whereas the linear
locus is a single line. In (c) the linear model has no rank-two locus; the nonlinear branches have
folds at $\theta=\pm\pi$.}
\label{fig:phase}
\end{figure}

The cubic obstruction can vanish or survive for equal unit metacurvatures. Fix $d\ne0$ and replace $R$ by
$\alpha R$ with $\alpha>0$. The metacurvature stays fixed, while
$4p_2=-\alpha^2\sigma^2+(\alpha^2-4d^2)\theta^2$. For $\alpha=2|d|$ the cubic obstruction survives. For
$\alpha>2|d|$ nondegeneracy of $p_2$ makes it vanish.

For panel (c) of Figure~\ref{fig:phase}, the condition for a nonzero real branch is
$|\sin(\theta/2)/(\theta/2)|\le 2/\pi$. On $(0,\pi)$, the function $\sin t/t$ decreases strictly and
attains $2/\pi$ at $t=\pi/2$. For $t\ge\pi$ one has $|\sin t/t|\le 1/\pi<2/\pi$. Hence the two
nonlinear components in panel (c) begin at $\theta=\pm\pi$ and do not return to the origin. In panel (b), the punctured nonlinear
Pfaffian locus at the threshold has four components, compared with two for the linear pencil. The tacnode
is obtained from $p=0$ by factoring $\theta^4$ out of $\theta^2-4\sin^2(\theta/2)$ and taking the
analytic square root of the resulting positive unit. Proposition~\ref{prop:secondary} counts the further
rank transitions as the sign of the Pfaffian on the $\theta$-axis changes.

\begin{Proposition}[Secondary rank-two transitions]\label{prop:secondary}
For $|d| > \frac12$, let $t_n \in (n\pi, (n+\frac12)\pi)$ \textup{(}$n \ge 1$\textup{)} be the unique
positive solutions of $\tan t = t$, and put $m_n = |\sin t_n|/t_n$. Set $\kappa = 1/(2|d|)$ and $N_d =
\#\{n \ge 1 : m_n > \kappa\}$. Then the rank-two locus of $\pi_{E_d}$ has $2(N_d + 1)$ connected
components, of which $2N_d$ have bounded base projection and two have unbounded base projection. At the
secondary critical values $|d| = 1/(2m_n)$, the base curve $\sigma^2 = \theta^2 - 16d^2\sin^2(\theta/2)$
develops a pair of ordinary nodes at $(\sigma,\theta) = (0, \pm 2t_n)$ as adjacent components of the base
zero set meet in the direction of decreasing $|d|$.
\end{Proposition}

\begin{proof}
Write $f_d(\theta) = \theta^2 - 16d^2\sin^2(\theta/2)$ and $t = |\theta|/2 > 0$. Then $f_d(\theta) \ge 0$
is equivalent to $|\sin t|/t \le \kappa$. On $(0,\pi)$, $\sin t/t$ decreases strictly from $1$ to $0$,
giving one simple zero of $f_d$. On each lobe $(n\pi, (n+1)\pi)$ ($n \ge 1$), the logarithmic derivative
$\cot t - 1/t$ has strictly negative derivative $-\csc^2 t + 1/t^2$ and tends to $\pm\infty$ at the
endpoints, so $|\sin t|/t$ attains a unique nondegenerate maximum $m_n$ at the root $t_n$ of $\tan t =
t$, with $m_n=|\cos t_n|=(1+t_n^2)^{-1/2}$, so $m_1>m_2>\cdots\to0$. Each lobe with $m_n > \kappa$ cuts
out a negative interval of $f_d$ bounded by two simple zeros, disconnecting the positive-$\theta$ curve
$\sigma^2 = f_d(\theta)$ into $N_d$ bounded loops (with smooth folds at simple zeros) and one unbounded
connected piece (possibly nodal at equality on a later lobe). When $m_n=\kappa$, the two zero-set sheets
meet at a nondegenerate zero minimum $\theta=2t_n$ of $f_d$. Locally
$f_d(\theta)=(\theta-2t_n)^2g(\theta)$ with $g(2t_n)>0$, giving the two distinct tangents of an ordinary
node. That point connects the two sheets and creates no new connected component. Reflection $\theta
\mapsto -\theta$ doubles the count, and taking the product with the connected fibre $V$ preserves
connected components.
\end{proof}

\section{Further questions}
The reconstruction theorem determines the full defect from unit metacurvature, not the full
multiplicative tensor independently of its linear part. The invariant cocycle remains essential for
unrestricted linearization, as the examples above and in Appendix~\ref{sec:appendix} demonstrate.
The spectral inverse describes the complete space of cocycle signals; characterizing its subset of
Lie bialgebra signals amounts to solving the co-Jacobi compatibility problem for the invariant part
and the reconstructed primitive, including at repeated and resonant weights.

The local Pfaffian criterion uses the special fact that $\Lambda^2 V$ carries a nondegenerate quadratic
form when $\dim V=4$, and that $\mathrm{SL}(V)$ acts locally through the full orthogonal Lie algebra of
that form. In higher even fibre dimensions the top Pfaffian does not distinguish intermediate ranks.
A corresponding equivalence criterion would require invariants and congruence constructions adapted
to additional rank strata. Even in dimension four, the local normal form does not settle whether an
analytic equivalence can extend along the entire base: the rank loci of Theorem~\ref{thm:phase} give
explicit obstructions. These two problems concern different aspects of linearization, respectively
local singular-fibre equivalence and global geometry.

\appendix

\section{Further consequences of the midpoint formula}\label{sec:appendix}
\subsection{Restricted measurements, agreement locus, and metric changes}
Let $B_a^\dagger$ denote the inverse of $B_a$ on $(\ker B_a)^\perp$, extended by zero on $\ker B_a$.

\begin{Proposition}[Subspace and directional recovery]\label{prop:restricted}
For any $a \in A$ \textup{(}including singular directions\textup{)}, the defect $\Delta(ta+v)$ for all $t
\in \R$ and $v \in V$ is given by \eqref{eq:intro-defect} with $r$ replaced by $(B_a^\dagger)^3
M(a,a,a)$. More generally, for any horizontal subspace $U \subset A$, two cobrackets have equal midpoint
defects on $U+V$ if and only if their metacurvatures agree on $U^3$. Evaluation at a single generic
element $a \in U$ suffices. In particular, a single generic directional value $M(a,a,a)$ determines the
entire global defect $\Delta$.
\end{Proposition}

\begin{proof}
By \eqref{eq:intro-M}, $(B_a^\dagger)^3 M(a,a,a)$ is the orthogonal projection of $r$ onto $(\ker
B_a)^\perp = \im B_a$. Both operator functions $2\sinh(tB_a/2) - tB_a$ and $\cosh(tB_a/2) - I$ annihilate
$\ker B_a$ before $S_v$ acts, so replacing $r$ by this projection leaves $\Delta(ta+v)$ unchanged for all
$t,v$. For a subspace $U \subset A$, the common kernel $\bigcap_{u\in U}\ker B_u$ is the sum of $W^T$ and
those weight blocks $N_\lambda$ with $\lambda|_U = 0$. Any $a \in U$ outside the finitely many proper
hyperplanes $\ker(\lambda|_U)$ has $\ker B_a = \bigcap_{u\in U}\ker B_u$, so $M(a,a,a)$ recovers the
projection of $r$ onto the complement of this common kernel and hence determines $\Delta$ on $U+V$.
Conversely, equality of defects on $U+V$ implies equality of horizontal cubics on $U$ by
\eqref{eq:intro-cubic} and hence equality of $M$ on $U^3$ by polarization.
\end{proof}

\begin{Corollary}[Agreement locus]\label{cor:agreement}
Write $r = \sum_\lambda r_\lambda$ in the real weight decomposition of $N$. Then
\[
\{a+v \in \g : \Delta(a+v) = 0\} = \Bigl(\bigcap_{r_\lambda \neq 0} \ker\lambda\Bigr) \oplus V.
\]
At any $a \in A$ outside all nonzero weight hyperplanes of $N$, the single value $\Delta(a)$ also
determines $r$.
\end{Corollary}

\begin{proof}
On a weight block $N_\lambda$ with $t = \lambda(a)$, the odd operator $2\sinh(B_a/2) - B_a$ has complex
multiplier $i(2\sin(t/2) - t)$, which vanishes only at $t = 0$. The shear term $S_v(\cosh(B_a/2)-I)r$
lies in $\Lambda^2 V$. If $\Delta(a+v) = 0$, projecting first to $A\wedge V$ forces the $A\wedge
V$-component of $r_\lambda$ to vanish whenever $\lambda(a) \neq 0$. Then $(\cosh(B_a/2)-I)$ kills the
$A\wedge V$-part of $r$, while $S_v$ kills the $\Lambda^2 V$-part, so the entire shear term vanishes.
Projecting the remaining odd term to $\Lambda^2 V$ forces $r_\lambda = 0$ whenever $\lambda(a) \neq 0$.
The converse is immediate, and for generic $a$ the operator $2\sinh(B_a/2)-B_a$ is invertible on $N$.
\end{proof}

One may also ask whether a different flat left-invariant metric on the same Lie algebra $\g$ eliminates
the dual metacurvature. Fix one flat metric splitting $\g = A\ltimes_D V$ as reference, and let
$p_{\mathcal I}\colon W \to W/{\mathcal I}$ be the quotient by ${\mathcal I} = W^\g$.

\begin{Proposition}[Changing the flat metric]\label{prop:metric}
For a fixed Lie bialgebra $(\g,\xi)$ admitting a flat left-invariant metric, there exists a flat
left-invariant metric with vanishing dual metacurvature if and only if there is $w \in V$ solving the
linear system
\begin{equation}\label{eq:metric}
p_{\mathcal I}\xi(D_a w) = p_{\mathcal I}\xi(a) \qquad (a \in A).
\end{equation}
The solutions parametrize all abelian complements of $V$ whose associated midpoint chart globally
linearizes $\pi_G$.
\end{Proposition}

\begin{proof}
If $V = \{0\}$, $A = \g$ is the unique complement and both sides of \eqref{eq:metric} vanish. Assume $V
\neq \{0\}$. Every abelian complement of $V$ is the graph $\{a + u(a) : a \in A\}$ of a linear map
$u\colon A \to V$ satisfying $D_a u(b) = D_b u(a)$. Choosing $b \in A$ outside all vector weight
hyperplanes makes $D_b$ invertible on $V$, so $u(a) = -D_a w$ for the unique $w = -D_b^{-1}u(b) \in V$.
This graph is $e^{\ad_w}A$, which is orthogonal to $V$ for the flat metric transported by the Lie algebra
automorphism $e^{\ad_w}$. Conversely, by Milnor's theorem, the orthogonal complement of $V$ in any flat
metric is abelian. For any complement the differentiated cocycle identity in Lemma~\ref{lem:avg} says
that equivariance is equivalent to invariant values on that complement. Hence by Theorem~\ref{thm:main},
vanishing of dual metacurvature for the complement $e^{\ad_w}A$ is equivalent to $\xi(a - D_a w) \in
{\mathcal I}$ for all $a \in A$, which is \eqref{eq:metric}.
\end{proof}

\subsection{Scope and limits of dual metacurvature}
In the exact case $\xi=\delta_r$ with $\M_H=0$, let $r_0$ be the torus average of $r$.
The equivariance criterion gives $\delta_{r-r_0}=0$. Since $r-r_0\in N$ and
$W^\g\subset W^T$, this implies $r=r_0\in W^T=\Lambda^2 A\oplus(\Lambda^2 V)^T$; the last equality
uses the absence of fixed vectors in $V$. Since $A$ is abelian and
$(\Lambda^2 V)^T\subset {\mathcal I}$ commutes with every bivector under the Schouten bracket,
$[r,r]=0$, recovering the triangularity theorem of Bahayou \cite[Theorem~3.3]{Bah23} (which also
establishes dual flatness and reverse metaflatness in this exact setting). Without exactness, however,
$\M_H = 0$ does not force the ordinary metric on $H$ to be flat.

\begin{Example}[Curvature of the dual]\label{ex:curved}
Use $R$ from Section~\ref{sec:examples} and set $\xi_\tau=R+\delta_{\tau s_1\wedge s_2}$. This is
equivariant and is nonexact since an averaged primitive would commute with both $s_i$, whereas
$R(s_i)\ne0$. Put $C_1=s_2^*$, $C_2=-s_1^*$, $E_i=e_i^*$ and $F_i=f_i^*$. Transposition gives commuting
triples
\[
 [E_i,F_i]=C_i,\qquad [C_i,E_i]=-\tau F_i,\qquad [C_i,F_i]=\tau E_i .
\]
Each triple satisfies Jacobi and has Killing matrix $\operatorname{diag}(-2\tau^2,2\tau,2\tau)$. Thus the
dual Lie algebra is a sum of two compact simple, Heisenberg or split simple factors as $\tau$ is
negative, zero or positive. For every $\tau$ the midpoint chart linearizes globally and $K_H=\M_H=0$.
Nevertheless $R_H\ne0$. Indeed a nonabelian nilpotent algebra cannot be Milnor, since every nilpotent
skew-adjoint rotation is zero, and a nonzero semisimple algebra is not solvable. At $\tau=-1$ every
adjoint operator in the orthonormal basis $(C_i,E_i,F_i)$ is skew-adjoint, so the
metric is bi-invariant and has sectional curvature $\frac14\|[E_i,F_i]\|^2 = 1/4$ on the
$(E_i,F_i)$-planes. By
Proposition~\ref{prop:BB}, $K_G\ne0$, so Hawkins's flat-connection construction does not apply in
reverse.
\end{Example}

The invariant part $\eta$ of a cobracket can decide global equivalence, even for identical nonzero defects.

\begin{Example}[Identical metacurvature and defect, opposite global outcomes]
On $\g = \ee \oplus \R y \oplus \R z$ with $y,z$ central and orthonormal to $(s,e,f)$, set
\[
\xi_c(s) = (cy + f)\wedge z, \qquad \xi_c(e) = \xi_c(f) = \xi_c(y) = \xi_c(z) = 0 \qquad (c \in \R).
\]
Each $\xi_c$ is the sum of an invariant-valued cocycle and $\delta_{e\wedge z}$. Its transpose takes
values in central $\R s^*$, so co-Jacobi holds. Under the fixed unit identification, every $c \in \R$
yields the same nonzero metacurvature $M(s,s,s) = -f\wedge z$ and the same global midpoint defect
$\Delta(a) = (2\sin(a/2)-a)f\wedge z$, where $a$ is the $s$-coordinate. Explicitly,
\[
P_{\xi_c} = (ca\,y + af)\wedge z, \qquad \Phi^*\pi_{\xi_c} = \bigl(ca\,y + 2\sin(a/2)f\bigr)\wedge z.
\]
Near the origin, multiplying the $f$-coordinate by $k(a)=2\sin(a/2)/a$ (with $k(0)=1$) maps the linear
model to the midpoint tensor. Its inverse gives a local analytic linearization for every $c$. Globally,
however, for $c = 0$ the zero set of $\Phi^*\pi_{\xi_0}$ is the disconnected union
$\bigsqcup_{n\in\mathbb{Z}}\{a = 2\pi n\}$, whereas $P_{\xi_0}$ vanishes only on $\{a = 0\}$. No global
diffeomorphism exists. For $c \neq 0$, the global real-analytic fibre shear $x_f \mapsto x_f +
(k(a)-1)x_y/c$ (leaving the remaining coordinates fixed) pushes $P_{\xi_c}$ to $\Phi^*\pi_{\xi_c}$ and is
tangent to the identity.
\end{Example}

\pdfbookmark[1]{References}{refs}

\end{document}